\documentclass[11pt]{amsart}
\usepackage{amsmath,amssymb,amsthm,amsfonts}
\usepackage{mathrsfs}
\usepackage[margin=1in]{geometry}
\usepackage[english]{babel}
\usepackage[hidelinks]{hyperref}
\numberwithin{equation}{section}
\newtheorem{theorem}{Theorem}[section]
\newtheorem{lemma}[theorem]{Lemma}
\newtheorem{proposition}[theorem]{Proposition}
\newtheorem{corollary}[theorem]{Corollary}
\newtheorem*{conjecture}{Conjecture}
\newtheorem{remark}{Remark}[section]
\newtheorem{example}{Example}[section]
\newcommand{\R}{\mathbb R}
\newcommand{\tr}{\operatorname{tr}}
\DeclareMathOperator{\Scal}{Scal}
\title[Total mean curvature of spin initial data sets]{Total mean curvature and rigidity for complete spin initial data sets}
\author{Tsz-Kiu Aaron Chow}
\address{Department of Mathematics, The Hong Kong University of Science and Technology, Clear Water Bay, Kowloon, Hong Kong}
\email{chowtka@ust.hk}
\thanks{The author is partially supported by the Hong Kong General Research Fund \#26310426 of the Hong Kong Research Grants Council and the National Natural Science Foundation of China under the Young Scientists Fund (Category C), Grant No.~NSFC26SC44.}
\date{}

\begin{document}
\begin{abstract}
We prove a sharp form of Gromov's conjecture on the total mean curvature of complete spin fillings and characterize all cases of equality. For a negative scalar curvature lower bound, equality holds precisely for hyperbolic balls and exponentially warped products over closed manifolds carrying a nonzero parallel spinor. We also establish a sharp spacetime analogue under the dominant energy condition. For initial data sets with weakly untrapped boundary, the existence of a nonzero harmonic spinor on the boundary forces equality in the dominant energy condition throughout the filling and yields a global spacelike embedding into a null dust spacetime. The proof uses a chiral boundary value problem for a modified Dirac operator on regularized Jang graphs over a compact exhaustion of the filling.
\end{abstract}

\maketitle

\section{Introduction}

Fix a closed Riemannian manifold $(\Sigma^{n-1},\sigma)$, $n\geq3$, and consider compact connected Riemannian fillings $(M^n,g)$ with $\partial M=\Sigma$ and $g|_{T\Sigma}=\sigma$. We denote by $H_\Sigma$ the mean curvature with respect to the outward unit normal $\nu$, so that $H_\Sigma=n-1$ on the unit sphere in $\R^n$. A basic question one can ask in Riemannian geometry is to what extent a lower bound for the scalar curvature of a filling controls the total mean curvature of its boundary.

Suppose that $(\Sigma,\sigma)$ admits a strictly convex isometric embedding into $\R^n$. By the positivity of the Brown--York mass due to Shi and Tam \cite{ShiTam}, the total mean curvature of $\Sigma$ in any spin filling with $\Scal_g\geq0$ and $H_\Sigma>0$ is bounded above by that of its image in $\R^n$.

This bound depends only on $(\Sigma,\sigma)$. More generally, Gromov proposed the following conjecture.

\begin{conjecture}[Gromov {\cite[p.~232]{GromovFour}}]
Let $(\Sigma,\sigma)$ be a closed Riemannian manifold and let $R_0\geq0$. There exists a constant $C(\Sigma,\sigma,R_0)$ such that every compact Riemannian filling $(M,g)$ of $(\Sigma,\sigma)$ with $\Scal_g\geq-R_0^2$ satisfies
\[
 \int_\Sigma H_\Sigma\,dA\leq C(\Sigma,\sigma,R_0) .
\]
\end{conjecture}

In every dimension $n\geq3$, B\"ar \cite[Theorem~B$'$]{BarLower} constructed compact spin fillings with fixed boundary metric and uniformly bounded scalar curvature for which $\int_\Sigma H_\Sigma\,dA\to+\infty$ and $\min_\Sigma H_\Sigma\to-\infty$. Z.~Wang \cite[Theorem~1.2]{WangUnbounded} showed that the total mean curvature is unbounded above even for scalar-flat metrics on the ball with unit round boundary. These examples suggest that the bound in Gromov's conjecture should also depend on $\min_\Sigma H_\Sigma$.

We illustrate this dependence by two consequences of Theorem~\ref{thm:riemannian-total-curvature} below. In both examples, we fix $\kappa\geq0$ and let $(M,g)$ range over all complete connected spin fillings of $(\Sigma,\sigma)$ inducing the prescribed spin structure and satisfying $\Scal_g\geq-n(n-1)\kappa^2$.

\begin{example}[The unit round sphere]\label{ex:round-sphere}
Suppose that $(\Sigma,\sigma)$ is the unit round sphere. Then
\[
 \max_{(M,g)}\left(\frac{1}{|\Sigma|_\sigma}\int_\Sigma H_\Sigma\,dA+\min_\Sigma H_\Sigma\right)
 =2(n-1)\sqrt{1+\kappa^2} .
\]
For $\kappa=0$, the Euclidean unit ball attains the maximum. For $\kappa>0$, the maximum is attained by the geodesic ball of radius $\kappa^{-1}\operatorname{arsinh}\kappa$ in hyperbolic space of sectional curvature $-\kappa^2$.
\end{example}

The maximum may also be attained by a noncompact filling.

\begin{example}[Manifolds carrying a parallel spinor]\label{ex:parallel-spinor}
Suppose that $(\Sigma,\sigma)$ is closed and connected and carries a nonzero parallel spinor. Then
\[
 \max_{(M,g)}\left(\frac{1}{|\Sigma|_\sigma}\int_\Sigma H_\Sigma\,dA+\min_\Sigma H_\Sigma\right)
 =2(n-1)\kappa .
\]
The maximum is attained by $([0,\infty)\times\Sigma,dt^2+e^{-2\kappa t}\sigma)$.
\end{example}

For compact fillings, several results are known under the additional assumption that $H_\Sigma$ is nonnegative. For $\Scal_g\geq0$ and $H_\Sigma>0$, Eichmair, Miao and Wang \cite[Theorem~2]{EichmairMiaoWang} extended the comparison theorem of Shi and Tam to star-shaped hypersurfaces with positive mean curvature and positive scalar curvature. Mantoulidis and Miao \cite{MantoulidisMiao} obtained an upper bound for arbitrary metrics on the two-sphere. For higher-dimensional spheres and tori, see Shi, Wang and Wei \cite{ShiWangWei} and Y.~Wang \cite{WangTori}, respectively. For $H_\Sigma\geq0$, W.~Wang and G.~Wei \cite[Corollary~1.10]{WangWei} proved the conjecture for orientable $\Sigma$ without a spin assumption.

More generally, suppose that $\Scal_g\geq-R_0^2$ and $H_\Sigma\geq-H_0$, where $R_0,H_0\geq0$. B\"ar \cite[Theorem~1]{BarTotal} and, independently, Frenck, Hanke and Hirsch \cite[Theorem~\textup{(C)} and (3.8)]{FrenckHankeHirsch} obtained an upper bound for compact spin fillings in all dimensions $n\geq3$ with at most linear growth in $R_0$ and $H_0$. For compact spin fillings of the unit round sphere with $\Scal_g\geq0$, the upper bound in Example~\ref{ex:round-sphere} also follows from B\"ar \cite[Theorem~3]{BarTotal} when $\min_\Sigma H_\Sigma\leq0$ and from Shi and Tam \cite{ShiTam} when $H_\Sigma>0$.

Lee, Lesourd and Unger \cite{LeeLesourdUnger} proposed studying Gromov's question for complete fillings. In this setting, Raulot \cite[Corollary~7]{Raulot2026} obtained a uniform bound for spin fillings with $\Scal_g\geq0$ and $H_\Sigma\geq0$.

In this paper, we establish a sharp form of Gromov's conjecture for complete spin fillings with connected boundary in every dimension $n\geq3$. We obtain an explicit upper bound for the total mean curvature in terms of $\min_\Sigma H_\Sigma$, the intrinsic Dirac operator $D^\Sigma$ of $(\Sigma,\sigma)$ and a lower bound for the scalar curvature of the filling. We impose no assumptions on the geometry at infinity.

Moreover, we characterize all cases of equality. In particular, for $\kappa>0$, the hyperbolic balls and the warped products described above exhaust the equality cases.

Throughout the paper, completeness refers to the length metric on $M$ including its boundary. In the following theorem we write $R_0=\sqrt{n(n-1)}\,\kappa$.

\begin{theorem}\label{thm:riemannian-total-curvature}
Let $(\Sigma^{n-1},\sigma)$, $n\geq3$, be a closed connected Riemannian spin manifold. Let $(M^n,g)$ be a complete connected Riemannian spin manifold with boundary $\Sigma$ inducing the prescribed metric and spin structure. Suppose that $\Scal_g\geq-n(n-1)\kappa^2$ on $M$ for some $\kappa\geq0$. Then
\[
\frac{1}{|\Sigma|_\sigma}\int_\Sigma H_\Sigma\,dA +\min_\Sigma H_\Sigma
\leq 2\sqrt{(n-1)^2\kappa^2+\frac{4}{|\Sigma|_\sigma}
\inf_{|\varphi|\equiv1}\int_\Sigma |D^\Sigma\varphi|^2\,dA},
\]
where the infimum is taken over smooth unit spinors on $(\Sigma,\sigma)$. At equality we have $H_\Sigma\equiv\sqrt{(n-1)^2\kappa^2+4\lambda^2}$, where $\lambda=\sqrt{\lambda_{\min}((D^\Sigma)^2)}$. The equality cases are as follows.
\begin{itemize}
\item[\textup{(i)}] If $\kappa=0$, equality holds if and only if $H_\Sigma$ is a nonnegative constant and $(M,g)$ carries a nonzero parallel spinor. If $M$ is noncompact, equality implies that $(M,g)$ is isometric to $([0,\infty)\times\Sigma,dt^2+\sigma)$.
\item[\textup{(ii)}] If $\kappa>0$, equality holds if and only if $(M,g)$ is isometric to
\[
 ([0,\infty)\times\Sigma,dt^2+e^{-2\kappa t}\sigma) ,
\]
where $(\Sigma,\sigma)$ carries a nonzero parallel spinor, or to a closed geodesic ball of radius $R>0$ in hyperbolic space of sectional curvature $-\kappa^2$. In the latter case, $H_\Sigma=(n-1)\kappa\coth(\kappa R)$ and $\sinh(\kappa R)=(n-1)\kappa/(2\lambda)$.
\end{itemize}
\end{theorem}

To obtain the upper bounds in Examples~\ref{ex:round-sphere} and~\ref{ex:parallel-spinor}, we take a unit Killing spinor on the unit round sphere and a unit parallel spinor on $(\Sigma,\sigma)$, respectively. The corresponding fillings have constant boundary mean curvature $(n-1)\sqrt{1+\kappa^2}$ and $(n-1)\kappa$, respectively. Hence both bounds are attained.

\begin{remark}
Estimate \eqref{eq:mean-curvature-parameter} also gives a bound of the form obtained by B\"ar \cite[Theorem~1]{BarTotal} for compact spin fillings. Under the hypotheses on the filling in Theorem~\ref{thm:riemannian-total-curvature}, suppose that $\Scal_g\geq-R_0^2$ on $M$ and $H_\Sigma\geq-H_0$ on $\Sigma$, where $R_0,H_0\geq0$. Then
\[
\frac{1}{|\Sigma|_\sigma}\int_\Sigma H_\Sigma\,dA
\leq 4\inf_{|\varphi|\equiv1}\left(\frac{1}{|\Sigma|_\sigma}\int_\Sigma|D^\Sigma\varphi|^2\,dA\right)^{1/2}
+\sqrt{\frac{n-1}{n}}\,R_0+H_0 .
\]
Indeed, the above inequality follows by taking $\kappa=R_0/\sqrt{n(n-1)}$ and $p=(n-1)\kappa+H_0+t$ in \eqref{eq:mean-curvature-parameter} and then minimizing over $t>0$. 

Moreover, for $\kappa=1$, the equality cases in Theorem~\ref{thm:riemannian-total-curvature}\textup{(ii)} are the two models in \cite[Remark~2]{HijaziMontielRoldan}.
\end{remark}

The proof of Theorem~\ref{thm:riemannian-total-curvature} is closely related to a spacetime analogue of Gromov's conjecture. Recall that an initial data set $(M,g,k)$ consists of a Riemannian manifold $(M,g)$ and a symmetric two-tensor $k$ on $M$. The energy density $\mu$ and the momentum density $J$ are given by
\[
 \mu=\tfrac12\bigl(\Scal_g+(\tr_g k)^2-|k|_g^2\bigr),\qquad J=\operatorname{div}_g k-d\tr_g k .
\]
The dominant energy condition is defined as $\mu\geq|J|_g$. For $k=0$,  it reduces to $\Scal_g\geq0$. More generally, for $k=\kappa g$, it is equivalent to the scalar curvature bound in Theorem~\ref{thm:riemannian-total-curvature}. In the proof of that theorem we exploit the freedom to choose $k$ among constant multiples of $g$.

For a given initial data set $(M,g,k)$ satisfying the dominant energy condition, it is natural to consider the corresponding filling problem for the length of the mean curvature vector of $\Sigma$ in spacetime. Assuming $H_\Sigma\geq|\tr_\Sigma k|$, one seeks an upper bound for the total spacetime mean curvature
\[
 \int_\Sigma\sqrt{H_\Sigma^2-(\tr_\Sigma k)^2}\,dA
\]
depending only on the intrinsic geometry of $\Sigma$.

For compact fillings with $H_\Sigma>|\tr_\Sigma k|$, this question has been studied in connection with the positivity of quasi-local mass. In dimension three, if $\Sigma$ has positive Gauss curvature, Liu and Yau \cite{LiuYau} bounded the total spacetime mean curvature by the total mean curvature of the convex isometric embedding of $(\Sigma,\sigma)$ into $\R^3$. For the corresponding result for spin fillings in higher dimensions, see \cite[Theorem~1.1]{ChowQuasilocal}. Without assuming the existence of a Euclidean embedding, Raulot \cite[Theorem~3]{Raulot2026} obtained an upper bound depending only on the intrinsic spin geometry of $\Sigma$ for spin fillings in dimensions $3\leq n\leq7$.

We obtain a sharp bound for complete spin fillings in every dimension $n\geq3$ and characterize all cases of equality. For $k=0$, we recover the inequality in Theorem~\ref{thm:riemannian-total-curvature} with $\kappa=0$ and $H_\Sigma\geq0$. At equality, the spacetime mean curvature is constant. If it is positive, the filling is a compact spacelike graph over a Riemannian manifold carrying a nonzero parallel spinor. If it vanishes, the filling admits an isometric embedding into a null dust spacetime.

\begin{theorem}\label{thm:total-curvature}
Let $(\Sigma^{n-1},\sigma)$, $n\geq3$, be a closed connected Riemannian spin manifold. Let $(M^n,g,k)$ be a complete connected spin initial data set with boundary $\Sigma$ inducing the prescribed metric and spin structure. If $\mu\geq|J|_g$ on $M$ and $H_\Sigma\geq|\tr_\Sigma k|$ on $\Sigma$, then
\[
\int_\Sigma \sqrt{H_\Sigma^2-(\tr_\Sigma k)^2}\,dA+|\Sigma|_\sigma\min_\Sigma \sqrt{H_\Sigma^2-(\tr_\Sigma k)^2}
\leq 4|\Sigma|_\sigma^{1/2}\inf_{|\varphi|\equiv1}\|D^\Sigma\varphi\|_{L^2(\Sigma)},
\]
where the infimum is taken over smooth unit spinors on $(\Sigma,\sigma)$. Equality holds if and only if one of the following holds.
\begin{itemize}
\item[\textup{(i)}] $M$ is compact and there exists $f\in C^\infty(M)$ with $f|_\Sigma=0$ and $k=(1+|df|_g^2)^{-\frac{1}{2}}\operatorname{Hess}_g f$ such that $(M,g+df\otimes df)$ carries a nonzero parallel spinor and its boundary has positive constant mean curvature with respect to the outward unit normal.
\item[\textup{(ii)}] $H_\Sigma=|\tr_\Sigma k|$ on $\Sigma$ and $(\Sigma,\sigma)$ carries a harmonic spinor of constant unit length.
\end{itemize}
In either case, we have $H_\Sigma=\sqrt{(\tr_\Sigma k)^2+4\lambda^2}$, where $\lambda=\sqrt{\lambda_{\min}((D^\Sigma)^2)}$.

In case \textup{(ii)}, $\mu=|J|_g$ on $M$. Moreover, there exist a positive smooth function $u$ and a smooth vector field $X$ on $M$ such that the Lorentzian metric
\[
 \mathbf g=-4u^2\,dt^2+g_{ij}(dx^i+X^i\,dt)(dx^j+X^j\,dt)
\]
on $\R\times M$ satisfies
\[
 \operatorname{Ric}_{\mathbf g}=\frac{\mu}{4u^2}K^\flat\otimes K^\flat,\qquad
 \mathbf g(K,K)\leq0,\qquad \mu\,\mathbf g(K,K)=0 ,
\]
where $K=\partial_t$ is a Killing vector field. The embedding $x\mapsto(0,x)$ has induced metric $g$ and second fundamental form $k$ with respect to its future unit normal $(\partial_t-X)/(2u)$.
\end{theorem}

\begin{remark}
More generally, a time-oriented Lorentzian manifold $(\mathcal N^{n+1},\mathbf g)$ is called a \emph{null dust spacetime} if at each point its Ricci tensor is of the form
\[
 \operatorname{Ric}_{\mathbf g}=V^\flat\otimes V^\flat ,
\]
where $V$ is either zero or a future-directed null vector \cite[\S1]{HuangLee}. In Theorem~\ref{thm:total-curvature}\textup{(ii)}, we may take $V=\frac{\sqrt{\mu}}{2u}K$.
\end{remark}

\begin{example}[A family of null dust fillings]\label{ex:vacuum-nonvacuum}
The warped product in Example~\ref{ex:parallel-spinor} with $\kappa=1$, which is an equality case of Theorem~\ref{thm:riemannian-total-curvature}\textup{(ii)}, also gives a family of equality cases in Theorem~\ref{thm:total-curvature}\textup{(ii)}.

For each constant $a\geq0$, consider the initial data set on $M=[0,\infty)\times\Sigma$ given by
\[
 g=dr^2+e^{-2r}\sigma,\qquad k=g+a\,dr\otimes dr .
\]
Since $\Scal_\sigma=0$, we have $\Scal_g=-n(n-1)$. Using $\Delta_g r=-(n-1)$, we obtain
\[
 \mu=(n-1)a,\qquad J=-(n-1)a\,dr .
\]
Moreover, on $\Sigma$ we have
\[
 H_\Sigma=\tr_\Sigma k=n-1,\qquad k(\nu,\cdot)|_{T\Sigma}=0 .
\]
Thus equality holds in Theorem~\ref{thm:total-curvature}\textup{(ii)} for every $a\geq0$, with the same boundary data. For $a=0$, the initial data are vacuum. For $a>0$, we have $\mu=|J|_g>0$ throughout $M$, so the Killing field in Theorem~\ref{thm:total-curvature}\textup{(ii)} is everywhere null.
\end{example}

For a related conjecture on the stationarity of fillings of Bartnik data, see Ellithy, Kakkat and McCormick \cite[Conjecture~3.15]{EllithyKakkatMcCormick}.

We next consider the rigidity assertion in Theorem~\ref{thm:total-curvature}\textup{(i)}. It follows from a weighted inequality for arbitrary spinors on $(\Sigma,\sigma)$. For compact fillings with $k=0$, this is the inequality of Hijazi and Montiel \cite[Proposition~9]{HijaziMontiel}. Hijazi, Montiel and Raulot \cite[Theorem~2]{HijaziMontielRaulot} proved the spacetime inequality for compact three-dimensional domains without interior apparent horizons and obtained a local isometric immersion in Minkowski space at equality. We prove the inequality for complete spin fillings in all dimensions $n\geq3$. Equality for a single nonzero spinor forces the filling to be compact and gives a global spacelike graph of constant boundary height.

\begin{theorem}\label{thm:boundary-form}
Let $(M^n,g,k)$, $n\geq3$, be a complete connected spin initial data set with nonempty compact connected boundary $\Sigma$. Suppose that $\mu\geq|J|_g$ on $M$ and $H_\Sigma>|\tr_\Sigma k|$ on $\Sigma$. For every smooth spinor $\varphi$ on $(\Sigma,\sigma)$, we have
\[
\int_\Sigma\frac{|D^\Sigma\varphi|^2}{\sqrt{H_\Sigma^2-(\tr_\Sigma k)^2}}\,dA
\geq\frac14\int_\Sigma\sqrt{H_\Sigma^2-(\tr_\Sigma k)^2}\,|\varphi|^2\,dA .
\]

Equality holds for some nonzero $\varphi$ if and only if $M$ is compact and there exists $f\in C^\infty(M)$ with $f|_\Sigma=0$ and $k=(1+|df|_g^2)^{-\frac{1}{2}}\operatorname{Hess}_g f$ such that $(M,g+df\otimes df)$ carries a nonzero parallel spinor. With $\partial_t$ future-directed, $x\mapsto(x,f(x))$ is a spacelike isometric embedding of $(M,g)$ into $(M\times\R,g+df\otimes df-dt^2)$ with second fundamental form $k$ for its future unit normal.
\end{theorem}

Applying Theorem~\ref{thm:boundary-form} to a harmonic spinor, we see that $D^\Sigma$ has trivial kernel. Applying the same theorem to an eigenspinor with eigenvalue of smallest absolute value $\lambda$, we obtain
\[
 \min_\Sigma\sqrt{H_\Sigma^2-(\tr_\Sigma k)^2}\leq2\lambda .
\]
For compact fillings with $k=g$, this estimate is due to Hijazi, Montiel and Rold\'an \cite[Theorem~2]{HijaziMontielRoldan}. Brendle, Tsiamis and Wang \cite{BrendleTsiamisWang} gave another proof for it. For general $k$, Raulot proved the estimate in dimension three in the absence of interior apparent horizons \cite[Theorem~1]{RaulotUntrapped} and for compact spin fillings in dimensions $3\leq n\leq7$ \cite[Theorem~1]{Raulot2026}.

More generally, we can formulate this estimate without imposing any sign condition on $H_\Sigma$. Moreover, we characterize all cases of equality, including the case where $D^\Sigma$ has a nontrivial kernel.

\begin{corollary}\label{thm:spectral-fillin}
Let $(M^n,g,k)$, $n\geq3$, be a complete connected spin initial data set with nonempty compact connected boundary $\Sigma$. Suppose that $\mu\geq|J|_g$ on $M$. Then
\[
\min_\Sigma\left(H_\Sigma-\sqrt{(\tr_\Sigma k)^2+4\lambda^2}\right)\leq0 ,
\]
where $\lambda=\sqrt{\lambda_{\min}((D^\Sigma)^2)}$.
\begin{itemize}
\item[\textup{(i)}] If $\lambda>0$, equality holds if and only if $M$ is compact and there exists $f\in C^\infty(M)$ with $f|_\Sigma=0$ and $k=(1+|df|_g^2)^{-\frac{1}{2}}\operatorname{Hess}_g f$ such that $(M,g+df\otimes df)$ carries a nonzero parallel spinor and its boundary has constant mean curvature $2\lambda$ with respect to the outward unit normal. In this case $H_\Sigma=\sqrt{(\tr_\Sigma k)^2+4\lambda^2}$ on $\Sigma$. With $\partial_t$ future-directed, $x\mapsto(x,f(x))$ is a spacelike isometric embedding of $(M,g)$ into $(M\times\R,g+df\otimes df-dt^2)$ with second fundamental form $k$.
\item[\textup{(ii)}] If $\lambda=0$, equality holds if and only if $H_\Sigma=|\tr_\Sigma k|$ on $\Sigma$. In this case $\mu=|J|_g$ on $M$. Moreover, there exist a positive smooth function $u$ and a smooth vector field $X$ on $M$ such that the Lorentzian metric
\[
 \mathbf g=-4u^2\,dt^2+g_{ij}(dx^i+X^i\,dt)(dx^j+X^j\,dt)
\]
on $\R\times M$ satisfies
\[
 \operatorname{Ric}_{\mathbf g}=\frac{\mu}{4u^2}K^\flat\otimes K^\flat,\qquad
 \mathbf g(K,K)\leq0,\qquad \mu\,\mathbf g(K,K)=0 ,
\]
where $K=\partial_t$ is a Killing vector field. The embedding $x\mapsto(0,x)$ has induced metric $g$ and second fundamental form $k$ with respect to its future unit normal $(\partial_t-X)/(2u)$.
\end{itemize}
\end{corollary}

The case $\lambda=0$ is of particular interest in connection with rigidity results for initial data sets satisfying the dominant energy condition.

Galloway \cite[Theorem~3.1]{Galloway} showed that if a weakly outermost marginally outer trapped surface admits no metric of positive scalar curvature, then $\mu=|J|_g$ in an outer neighborhood of the surface (see also \cite[Theorem~2.1(iv)]{EichmairGallowayMendes}). In dimensions $3\leq n\leq7$, Eichmair, Galloway and Mendes \cite[Theorem~1.2]{EichmairGallowayMendes} obtained a global rigidity theorem for compact bands under suitable topological assumptions and sign conditions on the null expansions on both sides of the band. Under the same sign conditions, Gl\"ockle \cite[Theorem~2]{Glockle} proved a corresponding result in arbitrary dimensions for compact spin bands with nonzero $\widehat A$-genus on one side.

We show that the existence of a nonzero harmonic spinor on a weakly untrapped boundary forces equality in the dominant energy condition throughout the filling. We do not assume that $\Sigma$ is weakly outermost. We impose no assumptions on the geometry at infinity.

\begin{corollary}\label{cor:harmonic-boundary}
Let $(M^n,g,k)$, $n\geq3$, be a complete connected spin initial data set with nonempty compact connected boundary $\Sigma$. Suppose that $\mu\geq|J|_g$ on $M$ and $H_\Sigma\geq|\tr_\Sigma k|$ on $\Sigma$. If $\ker D^\Sigma\ne0$, then
\[
 H_\Sigma=|\tr_\Sigma k|\quad\text{on }\Sigma,\qquad
 \mu=|J|_g\quad\text{on }M .
\]
Moreover, $(M,g)$ admits a spacelike isometric embedding into a null dust spacetime with second fundamental form $k$ as in Corollary~\ref{thm:spectral-fillin}\textup{(ii)}.
\end{corollary}

\begin{proof}
Since $\lambda=0$ and $H_\Sigma\geq|\tr_\Sigma k|$ on $\Sigma$, equality holds in Corollary~\ref{thm:spectral-fillin}\textup{(ii)}.
\end{proof}

In particular, if the $\alpha$-invariant of $\Sigma$ with respect to the induced spin structure is nonzero, the index theorem gives $\ker D^\Sigma\ne0$ for every metric on $\Sigma$ \cite[\S1]{AmmannDahlHumbert}. Thus the topology of a weakly untrapped boundary can force equality in the dominant energy condition throughout the filling and the existence of a global spacelike embedding into a null dust spacetime.

We also record two consequences of Corollary~\ref{cor:harmonic-boundary} for complete Riemannian spin fillings.

\begin{remark}
Let $(M^n,g)$, $n\geq3$, be a complete connected Riemannian spin manifold with nonempty compact connected boundary $(\Sigma,\sigma)$. Suppose that $\ker D^\Sigma\ne0$. Taking $k=0$ and $k=\kappa g$, respectively, and applying Lemma~\ref{lem:harmonic-boundary-filling}, we obtain the following assertions.
\begin{itemize}
\item[\textup{(i)}] Suppose that $\Scal_g\geq0$ on $M$ and $H_\Sigma\geq0$ on $\Sigma$. Then $H_\Sigma=0$ and $(M,g)$ carries a nonzero parallel spinor. If $M$ is noncompact, then $(M,g)$ is isometric to $([0,\infty)\times\Sigma,dt^2+\sigma)$.
\item[\textup{(ii)}] Suppose that $\Scal_g\geq-n(n-1)\kappa^2$ on $M$ and $H_\Sigma\geq(n-1)\kappa$ on $\Sigma$ for some $\kappa>0$. Then $(M,g)$ is isometric to $([0,\infty)\times\Sigma,dt^2+e^{-2\kappa t}\sigma)$.
\end{itemize}
In both cases, every harmonic spinor on $(\Sigma,\sigma)$ is parallel.

For compact $M$, assertion \textup{(i)} is due to Cecchini, Hirsch and Zeidler \cite[Proposition~3.2]{CecchiniHirschZeidler}. Galloway and Jang \cite[Theorem~3.2]{GallowayJang} obtained the above splittings for noncompact $M$ under the assumptions that $\Sigma$ is weakly outermost and admits no metric of positive scalar curvature. Here we impose no condition on the mean curvature of hypersurfaces in $M^\circ$ homologous to $\Sigma$.
\end{remark}

\medskip
\noindent\textbf{Outline of the proofs.} The main difficulty in Theorem~\ref{thm:total-curvature} is that the spacetime mean curvature may vanish, whereas the inequality in Theorem~\ref{thm:boundary-form} involves its reciprocal. To overcome this difficulty, we establish in Section~\ref{sec:finite} a one-parameter family of boundary inequalities. We develop further the spinorial approach to regularized Jang graphs introduced in our work on quasilocal mass \cite{ChowQuasilocal}. A suitable choice of potential in the Dirac equation allows us to work on a compact exhaustion of $M$ without imposing any conditions at infinity.

A further difficulty in the rigidity argument is that we have a priori estimates for the regularized Jang equation only near the boundary. In Section~\ref{sec:equality} we show that equality in Theorem~\ref{thm:boundary-form} gives a parallel spinor on the limiting graph over a collar of $\Sigma$. We establish an extension theorem for parallel spinors which enables us to recover the graph on all of $M$.

In Section~4 we prove Theorem~\ref{thm:total-curvature} by choosing the parameter in the boundary estimate according to the difference between the average and the minimum of the spacetime mean curvature. A variation of the boundary spinor shows that the inequality is strict unless the spacetime mean curvature is constant. The rigidity assertion then follows from Corollary~\ref{thm:spectral-fillin}.

To deduce Theorem~\ref{thm:riemannian-total-curvature} from Theorem~\ref{thm:total-curvature}, the natural choice is $k=\kappa g$. However, this would require $H_\Sigma\geq(n-1)\kappa$, whereas $H_\Sigma$ may change sign. We exploit the freedom to choose $k$ in the initial data set $(M,g,k)$. By varying $k$ among constant multiples of $g$ and retaining the contribution of the energy density in the spinorial estimate, we show that the reverse inequality in Theorem~\ref{thm:riemannian-total-curvature} forces $H_\Sigma$ to be constant and at least $(n-1)\kappa$. We can then apply Theorem~\ref{thm:total-curvature} with $k=\kappa g$.

Finally, in Appendix~\ref{app:null-dust} we establish the null dust embedding in Theorem~\ref{thm:total-curvature}\textup{(ii)} by studying the obstruction to deforming the initial data while preserving the dominant energy condition. An essential point is to establish positivity of the lapse up to the boundary.

\medskip
\noindent\textbf{Disclosure of AI tools.} The author developed the mathematical ideas and arguments presented in this paper. ChatGPT 6 was used to assist with calculations, checking proof details, and revising the exposition. The author takes full responsibility for the mathematical content and the final manuscript.

\section{A boundary estimate on regularized Jang graphs}\label{sec:finite}

Let $(M^n,g,k)$, $n\geq3$, be a complete connected spin initial data set with nonempty compact connected boundary $\Sigma$. Fix a real number $w\geq0$.
Associated to a smooth function $f_j$ on a domain $M_j\subseteq M$, we define the data
\[
\begin{aligned}
g_j&=g+df_j\otimes df_j,&\qquad A_j&=\frac{\operatorname{Hess}_g f_j}{\sqrt{1+|df_j|_g^2}},\\
W_j&=\frac{\nabla^g f_j}{\sqrt{1+|df_j|_g^2}},& g_j(X_j,\cdot)&=(A_j-k)(W_j,\cdot).
\end{aligned}
\]
Let $\nu_j$ and $H_j$ denote the outward unit normal and the mean curvature of $\partial M_j$ in $(M_j,g_j)$.

\begin{lemma}\label{lem:exhaustion}
Suppose that
\[
\mu-|J|_g\geq-2w^2\quad\text{on }M,\qquad H_\Sigma>|\tr_\Sigma k|\quad\text{on }\Sigma .
\]
Then there exist smooth compact connected domains $M_j$ exhausting $M$, real numbers $t_j\downarrow0$ and smooth functions $f_j,w_j$ on $M_j$, with $w_j>0$, such that the following hold.
\begin{itemize}
\item[\textup{(i)}] The functions $f_j$ satisfy
\[
 \tr_{g_j}(A_j-k)=t_jf_j\quad\text{on }M_j,\qquad f_j|_\Sigma=0 .
\]
There is a closed collar $U$ of $\Sigma$ such that $\sup_j\|f_j\|_{C^m(U,g)}<\infty$ for every $m\geq0$.
\item[\textup{(ii)}] On $M_j$ we have
\begin{equation}\label{eq:exhaust-bulk}
\frac{\Scal_{g_j}-2|X_j|_{g_j}^2+2\operatorname{div}_{g_j}X_j}{4}
+w_j^2-|dw_j|_{g_j}\geq\tfrac14|A_j-k|_{g_j}^2 .
\end{equation}
\item[\textup{(iii)}] We have $w_j\to w$ uniformly on $\Sigma$ and
\begin{equation}\label{eq:exhaust-bdy}
 H_j-g_j(X_j,\nu_j)\geq
 \begin{cases}
  \sqrt{H_\Sigma^2-(\tr_\Sigma k)^2} &\text{on }\Sigma,\\
  -2w_j &\text{on }\partial M_j\setminus\Sigma .
 \end{cases}
\end{equation}
\end{itemize}
\end{lemma}

\begin{proof}
We first prove \textup{(i)}. Choose a cutoff function $\eta\in C^\infty(\R,[0,1])$ with $\eta=0$ on $(-\infty,0]$ and $\eta=1$ on $[1,\infty)$. By \cite[Theorem~1]{AzagraFerreraLopezMesasRangel}, there exists $\rho\in C^\infty(M^\circ)$ such that
\[
 \left|\rho-\tfrac12 d_g(\cdot,\Sigma)\right|\leq1,\qquad |d\rho|_g\leq1 .
\]
Define a function $r(x)$ on $M$ by
\[
 r(x)=\int_0^{\rho(x)-2}\eta(s)\,ds .
\]
Then $r$ vanishes near $\Sigma$ and extends by zero to a smooth proper function on $M$ with $|dr|_g=\eta(\rho-2)|d\rho|_g\leq1$ on $M^\circ$.

We choose positive regular values $R_j$ of $r$ with $R_{j+1}>R_j+1$. For each $j$, let $M_j$ be the connected component of $\{r\leq R_j\}$ containing $\Sigma$. Since $r|_\Sigma=0$ and $|dr|_g\leq1$, we have
\[
 \{x\in M:d_g(x,\Sigma)<R_j\}\subseteq M_j .
\]
Thus $M_j$ exhaust $M$ and $r=R_j$ on $\partial M_j\setminus\Sigma$.

On $M_{j+1}$, consider the conformal metric
\[
 \widetilde g_j=e^{2C_j(r-R_{j+1})\eta(r-R_j)}g .
\]
Then $\widetilde g_j=g$ on $M_j$ and on $\partial M_{j+1}$. On $\partial M_{j+1}\setminus\Sigma$, the outward unit normal is $\nabla^g r/|dr|_g$,  and $\eta(r-R_j)=1$. Hence
\[
\begin{aligned}
 H_{\partial M_{j+1}}(\widetilde g_j)
 =H_{\partial M_{j+1}}(g)+(n-1)C_j|dr|_g
 >|\tr_{\partial M_{j+1}}k|
\end{aligned}
\]
for sufficiently large $C_j>0$, since $R_{j+1}$ is a regular value.

Set $K_j=1+\|\tr_g k\|_{L^\infty(M_j)}$ and choose $t_j\downarrow0$ such that
\[
 0<t_j<1,\qquad \sqrt{K_j}\,t_j^{1/3}\leq j^{-1} .
\]
By \cite[Lemma~2.2]{EichmairPlateau}, there exists a solution of the regularized Jang equation on $(M_{j+1},\widetilde g_j)$ whose restriction $f_j$ to $M_j$ is smooth and satisfies the equation in \textup{(i)}. Applying \cite[Proposition~2.1(ii)]{ChowQuasilocal} with $\tau=0$ on a fixed collar of $\Sigma$ in $M_1$, we obtain a closed subcollar $U$ such that
\[
 \sup_j\|f_j\|_{C^m(U,g)}<\infty\qquad(m\geq0).
\]

We next prove \textup{(ii)}. For each $j$ let $\delta_j>0$ and define
\[
 \widetilde w_j=\sqrt{K_j\bigl(t_j\sqrt{1+f_j^2}+t_j^{2/3}\bigr)},\qquad
 w_j=w+\widetilde w_j+\frac{1}{R_j-r+\delta_j} .
\]
Since $dw_j=d\widetilde w_j+\frac{dr}{(R_j-r+\delta_j)^2}$, we obtain
\[
\begin{aligned}
 w_j^2-|dw_j|_{g_j}
 &\geq w^2+\widetilde w_j^2-|d\widetilde w_j|_{g_j}
 +\frac{1-|dr|_{g_j}}{(R_j-r+\delta_j)^2}\\
 &\geq w^2+\widetilde w_j^2-|d\widetilde w_j|_{g_j},
\end{aligned}
\]
where we have used $|dr|_{g_j}\leq|dr|_g\leq1$. Hence by \cite[Lemma~2.2]{ChowQuasilocal},
\[
\begin{aligned}
 &\frac{\Scal_{g_j}-2|X_j|_{g_j}^2+2\operatorname{div}_{g_j}X_j}{4}
 +w_j^2-|dw_j|_{g_j}\\
 &\geq\tfrac14|A_j-k|_{g_j}^2+\tfrac12\bigl(\mu-J(W_j)\bigr)+w^2\\
 &\geq\tfrac14|A_j-k|_{g_j}^2+\tfrac12(\mu-|J|_g)+w^2\\
 &\geq\tfrac14|A_j-k|_{g_j}^2 .
\end{aligned}
\]

For \textup{(iii)}, restricting $w_j$ to $\Sigma$, we obtain
\[
\begin{aligned}
 0\leq w_j|_\Sigma-w
 &=\sqrt{K_j(t_j+t_j^{2/3})}+\frac{1}{R_j+\delta_j}\\
 &=\sqrt{K_j}\,t_j^{1/3}\sqrt{1+t_j^{1/3}}+\frac{1}{R_j+\delta_j}\\
 &\leq\frac{\sqrt{2}}{j}+\frac{1}{R_j}\longrightarrow0 .
\end{aligned}
\]
Moreover, \cite[Lemma~2.3]{ChowQuasilocal} gives
\[
 H_j-g_j(X_j,\nu_j)\geq\sqrt{H_\Sigma^2-(\tr_\Sigma k)^2}\qquad\text{on }\Sigma .
\]
Moreover, we have $r=R_j$ on $\partial M_j\setminus\Sigma$. Choosing $\delta_j>0$ sufficiently small, we obtain
\[
 H_j-g_j(X_j,\nu_j)\geq-\frac{2}{\delta_j}\geq-2w_j.
\]
\end{proof}

Let $W$ be a Hermitian vector bundle over $M$ equipped with a flat unitary connection $\nabla^W$. As in \cite[\S4]{ChowQuasilocal}, we consider the bundle
\[
 \mathcal S_g=\mathbb S_g\oplus\mathbb S_g,\qquad
 \mathcal E_g=\mathcal S_g\otimes W .
\]
We denote by $\nabla^g$ the connection on $\mathcal E_g$ induced by the spin connection and $\nabla^W$, and by $\mathscr D_g$ the corresponding Dirac operator. We define the Clifford multiplication $\gamma_g$ and the involution $\Gamma$ similarly as in \cite[\S4]{ChowQuasilocal}. Moreover, We define for each $j$ the bundle $\mathcal E_{g_j}=\mathcal S_{g_j}\otimes W|_{M_j}$, and adopt the same notations.

On $\partial M_j$, define the chirality operator $\chi_j=\Gamma\gamma_{g_j}(\nu_j)$. The boundary Dirac operator is given by
\[
\mathscr D^{\partial M_j}
=\sum_{b=1}^{n-1}\gamma_{g_j}(\nu_j)\gamma_{g_j}(e_b)\nabla^{g_j}_{e_b}
+\frac{H_j}{2}\operatorname{Id},
\]
where $e_1,\ldots,e_{n-1}$ is a local $g_j$-orthonormal frame of $T\partial M_j$. Since $g_j|_{T\Sigma}=g|_{T\Sigma}=\sigma$, we can identify $\mathcal E_{g_j}|_\Sigma$ with $\mathcal E_g|_\Sigma$. On $\Sigma$ the restrictions of $\chi_j$ and $\mathscr D^{\partial M_j}$ agree with $\chi=\Gamma\gamma_{g}(\nu)$ and $\mathscr D^\Sigma=\sum_{b=1}^{n-1}\gamma_{g}(\nu)\gamma_{g}(e_b)\nabla^{g}_{e_b}
+\frac{H_\Sigma}{2}\operatorname{Id}$, respectively.

\begin{proposition}\label{prop:finite}
Suppose that
\[
\mu-|J|_g\geq-2w^2\quad\text{on }M,\qquad H_\Sigma>|\tr_\Sigma k|\quad\text{on }\Sigma .
\]
Let $M_j,f_j,w_j$ be given by Lemma~\ref{lem:exhaustion}. Let $\psi\in C^\infty(\Sigma,\mathcal E_g|_\Sigma)$ satisfy $\chi\psi=-\psi$. For each $j$ there exists $s_j\in C^\infty(M_j,\mathcal E_{g_j})$ satisfying
\[
(\mathscr D_{g_j}+w_j\Gamma)s_j=0\quad\text{on }M_j,\qquad
(1-\chi_j)s_j=
\begin{cases}
\psi & \text{on }\Sigma,\\
0 & \text{on }\partial M_j\setminus\Sigma .
\end{cases}
\]
Moreover, we have the inequality
\begin{equation}\label{eq:finite-square}
\begin{aligned}
&\int_{M_j}\bigl(4|\nabla^{g_j}s_j|^2+2|A_j-k|_{g_j}^2|s_j|^2\bigr)\,dV_{g_j}\\
&\quad+\int_\Sigma\left(\sqrt{H_\Sigma^2-(\tr_\Sigma k)^2}+2w_j\right)
\left|(1+\chi)s_j-\frac{2\mathscr D^\Sigma\psi}{\sqrt{H_\Sigma^2-(\tr_\Sigma k)^2}+2w_j}\right|^2dA\\
&\leq\int_\Sigma\left(\frac{4|\mathscr D^\Sigma\psi|^2}{\sqrt{H_\Sigma^2-(\tr_\Sigma k)^2}+2w_j}
-\left(\sqrt{H_\Sigma^2-(\tr_\Sigma k)^2}-2w_j\right)|\psi|^2\right)dA .
\end{aligned}
\end{equation}
\end{proposition}

\begin{proof}
We extend $\psi$ by the zero section on $\partial M_j\setminus\Sigma$. Applying \cite[Lemma~4.3(i)]{ChowQuasilocal} with $v=w_j$ and datum $\psi/2$ gives $s_j$ with $(1-\chi_j)s_j=\psi$ on $\partial M_j$. In particular, $\psi$ and $(1+\chi_j)s_j$ are orthogonal. Since $\mathscr D^{\partial M_j}$ is formally self-adjoint and anticommutes with $\chi_j$, we have
\[
2\operatorname{Re}\int_{\partial M_j}\langle\mathscr D^{\partial M_j}s_j,s_j\rangle\,dA_{g_j}
=\operatorname{Re}\int_\Sigma\langle\mathscr D^\Sigma\psi,(1+\chi)s_j\rangle\,dA .
\]
By the Weitzenb\"ock and Green formulas as in \cite[(5.4)--(5.6)]{ChowQuasilocal}, and \eqref{eq:exhaust-bulk} and \eqref{eq:exhaust-bdy}, we have
\begin{align*}
&\int_{M_j}\bigl(4|\nabla^{g_j}s_j|^2+2|A_j-k|_{g_j}^2|s_j|^2\bigr)\,dV_{g_j}\\
&\leq 8\operatorname{Re}\int_{\partial M_j}\langle\mathscr D^{\partial M_j}s_j,s_j\rangle\,dA_{g_j}\\
&\quad-4\int_{\partial M_j}\bigl((H_j-g_j(X_j,\nu_j))|s_j|^2+2w_j\langle\chi_js_j,s_j\rangle\bigr)\,dA_{g_j}\\
&=4\operatorname{Re}\int_\Sigma\langle\mathscr D^\Sigma\psi,(1+\chi)s_j\rangle\,dA
-\int_\Sigma\bigl(H_j-g_j(X_j,\nu_j)-2w_j\bigr)|\psi|^2\,dA\\
&\quad-\int_{\partial M_j}\bigl(H_j-g_j(X_j,\nu_j)+2w_j\bigr)|(1+\chi_j)s_j|^2\,dA_{g_j}\\
&\leq\int_\Sigma\left(\frac{4|\mathscr D^\Sigma\psi|^2}{\sqrt{H_\Sigma^2-(\tr_\Sigma k)^2}+2w_j}
-\left(\sqrt{H_\Sigma^2-(\tr_\Sigma k)^2}-2w_j\right)|\psi|^2\right)dA\\
&\quad-\int_\Sigma\left(\sqrt{H_\Sigma^2-(\tr_\Sigma k)^2}+2w_j\right)
\left|(1+\chi)s_j-\frac{2\mathscr D^\Sigma\psi}{\sqrt{H_\Sigma^2-(\tr_\Sigma k)^2}+2w_j}\right|^2dA .
\end{align*}
\end{proof}

\begin{corollary}\label{cor:boundary-estimate}
Suppose that one of the following holds.
\begin{itemize}
\item[\textup{(i)}] $\mu-|J|_g\geq-2w^2$ on $M$ and $H_\Sigma>|\tr_\Sigma k|$ on $\Sigma$.
\item[\textup{(ii)}] $\mu\geq|J|_g$ on $M$, $H_\Sigma\geq|\tr_\Sigma k|$ on $\Sigma$ and $w>0$.
\end{itemize}
Then for every $\psi\in H^1(\Sigma,\mathcal E_g|_\Sigma)$ satisfying $\chi\psi=-\psi$, we have
\begin{equation}\label{eq:shifted}
\int_\Sigma\left(\sqrt{H_\Sigma^2-(\tr_\Sigma k)^2}-2w\right)|\psi|^2\,dA
\leq 4\int_\Sigma\frac{|\mathscr D^\Sigma\psi|^2}{\sqrt{H_\Sigma^2-(\tr_\Sigma k)^2}+2w}\,dA .
\end{equation}
\end{corollary}

\begin{proof}
By density, we may assume that $\psi$ is smooth.

For \textup{(i)}, since $w_j\to w$ uniformly on $\Sigma$, the assertion follows by letting $j\to\infty$ in \eqref{eq:finite-square}.

For \textup{(ii)}, let $\nu$ be the outward unit normal to $\Sigma$. Choose a cutoff function $\eta\in C_c^\infty(M)$ satisfying $\eta|_\Sigma=0$ and $(n-1)\nu(\eta)=1$. Consider the conformal metrics $g_\varepsilon=e^{2\varepsilon \eta}g$. For sufficiently small $\varepsilon>0$, we have
\[
\begin{aligned}
 g_\varepsilon|_{T\Sigma}&=\sigma,\\
 H_\Sigma(g_\varepsilon)&=H_\Sigma+(n-1)\varepsilon\nu(\eta)=H_\Sigma+\varepsilon>|\tr_\Sigma k|,\\
 \mu_\varepsilon-|J_\varepsilon|_{g_\varepsilon}&\geq\mu-|J|_g-C\varepsilon\geq-C\varepsilon\geq-2w^2 .
\end{aligned}
\]
Applying \textup{(i)} to $(M,g_\varepsilon,k)$ and letting $\varepsilon\downarrow0$ gives \eqref{eq:shifted}.
\end{proof}

\section{Extension of parallel spinors}\label{sec:equality}

Let $(M^n,g,k)$, $n\geq3$, be a complete connected spin initial data set with nonempty compact connected boundary $\Sigma$. Suppose that $\mu\geq|J|_g$ on $M$. We adopt the notation of Section~\ref{sec:finite}.

\subsection{Equality on the collar}

\begin{lemma}\label{lem:spinor-poincare}
Let $D\subseteq M$ be a smooth compact connected domain containing a collar of $\Sigma$. There exists a constant $C_D>0$ such that
\[
 \|s\|_{H^1(D)}\leq C_D\bigl(\|\nabla^g s\|_{L^2(D)}+\|s|_\Sigma\|_{L^2(\Sigma)}\bigr)
\]
for every $s\in H^1(D,\mathcal E_g)$.
\end{lemma}

\begin{proof}
As in \cite[proof of Lemma~5.6(i)]{ChowQuasilocal}, we apply the Poincar\'e and Sobolev trace inequalities to $|s|$ and use Kato's inequality to obtain
\[
\begin{aligned}
 \|s\|_{L^2(D)}
 &\leq C_D\bigl(\|d|s|\|_{L^2(D)}+\|s|_\Sigma\|_{L^2(\Sigma)}\bigr)\\
 &\leq C_D\bigl(\|\nabla^g s\|_{L^2(D)}+\|s|_\Sigma\|_{L^2(\Sigma)}\bigr).
\end{aligned}
\]
This proves the assertion.
\end{proof}

\begin{lemma}\label{lem:equality-collar}
Suppose that $H_\Sigma>|\tr_\Sigma k|$ on $\Sigma$ and that equality holds in \eqref{eq:shifted} with $w=0$ for some $0\ne\psi\in C^\infty(\Sigma,\mathcal E_g|_\Sigma)$ satisfying $\chi\psi=-\psi$. There exist a collar $U$ of $\Sigma$ and a function $f\in C^\infty(U)$ satisfying
\[
\operatorname{Hess}_g f=\sqrt{1+|df|_g^2}\,k\quad\text{on }U,\qquad f=0\quad\text{on }\Sigma .
\]
Moreover, Let $\bar g=g+df\otimes df$. Then the bundle $\mathcal E_{\bar g}$ admits a nonzero parallel section on $U$, and the mean curvature of $\Sigma$ with respect to the outward $\bar g$-unit normal equals $\sqrt{H_\Sigma^2-(\tr_\Sigma k)^2}$.
\end{lemma}

\begin{proof}
We take $w=0$ and apply Lemma~\ref{lem:exhaustion}. After passing to a subsequence, $f_j\to f$ smoothly on the collar $U$ given by Lemma~\ref{lem:exhaustion}, with $f|_\Sigma=0$. Let $s_j$ be given by Proposition~\ref{prop:finite}. Since $w_j\to0$ uniformly on $\Sigma$ and equality holds in \eqref{eq:shifted}, the right-hand side of \eqref{eq:finite-square} tends to zero. Hence
\[
 \int_U\bigl(|\nabla^{g_j}s_j|^2+|A_j-k|_{g_j}^2|s_j|^2\bigr)\,dV_{g_j}\longrightarrow0
\]
and, since $\min_\Sigma\sqrt{H_\Sigma^2-(\tr_\Sigma k)^2}>0$, we have
\[
 s_j|_\Sigma=\tfrac12\bigl(\psi+(1+\chi)s_j|_\Sigma\bigr)
 \longrightarrow\frac{\psi}{2}+\frac{\mathscr D^\Sigma\psi}{\sqrt{H_\Sigma^2-(\tr_\Sigma k)^2}}
 \qquad\text{in }L^2(\Sigma).
\]

We identify $\mathcal E_{\bar g}$ with $\mathcal E_{g_j}$ on $U$ by the spinor bundle isomorphism induced by $(\bar g^{-1}g_j)^{-1/2}$. Since $g_j\to\bar g$ smoothly on $U$, we apply Lemma~\ref{lem:spinor-poincare} to $(U,\bar g)$, which gives
\[
\begin{aligned}
 \|s_j\|_{H^1(U,\bar g)}
 &\leq C\bigl(\|\nabla^{\bar g}s_j\|_{L^2(U,\bar g)}+\|s_j|_\Sigma\|_{L^2(\Sigma)}\bigr)\\
 &\leq C\bigl(\|\nabla^{g_j}s_j\|_{L^2(U,g_j)}+\|s_j|_\Sigma\|_{L^2(\Sigma)}\bigr)+o(1)\|s_j\|_{L^2(U,\bar g)}\\
 &\leq C+o(1)\|s_j\|_{L^2(U,\bar g)} .
\end{aligned}
\]
Thus $\|s_j\|_{H^1(U,\bar g)}\leq C$ and $\nabla^{\bar g}s_j\to0$ in $L^2(U,\bar g)$. Applying Lemma~\ref{lem:spinor-poincare} to $s_j-s_\ell$, we obtain
\[
 \|s_j-s_\ell\|_{H^1(U,\bar g)}
 \leq C\bigl(\|\nabla^{\bar g}(s_j-s_\ell)\|_{L^2(U,\bar g)}+\|(s_j-s_\ell)|_\Sigma\|_{L^2(\Sigma)}\bigr)\longrightarrow0 .
\]
Hence $s_j\to\Phi$ in $H^1(U,\bar g)$, where
\[
 \nabla^{\bar g}\Phi=0,\qquad (1-\chi)\Phi|_\Sigma=\psi\ne0 .
\]
Since $|\Phi|$ is a positive constant and $A_j\to\operatorname{Hess}_g f/\sqrt{1+|df|_g^2}$ uniformly on $U$, we obtain as in \cite[proof of Lemma~5.6(ii)]{ChowQuasilocal} that
\[
 |\Phi|^2\int_U\left|\frac{\operatorname{Hess}_g f}{\sqrt{1+|df|_g^2}}-k\right|_{\bar g}^2\,dV_{\bar g}
 =\lim_{j\to\infty}\int_U|A_j-k|_{g_j}^2|s_j|^2\,dV_{g_j}=0 .
\]

Now let $\nu$ denotes the outward $g$-unit normal to $\Sigma$. Since $f|_\Sigma=0$ and $\operatorname{Hess}_g f=\sqrt{1+|df|_g^2}\,k$, the calculation in \cite[proof of Lemma~2.3]{ChowQuasilocal} gives
\begin{equation}\label{eq:base-boundary}
\begin{aligned}
 \tr_\Sigma k&=\frac{\nu(f)H_\Sigma}{\sqrt{1+\nu(f)^2}},\\
 H_{\bar g}&=\sqrt{1+\nu(f)^2}\,H_\Sigma-\nu(f)\tr_\Sigma k
 =\frac{H_\Sigma}{\sqrt{1+\nu(f)^2}}=\sqrt{H_\Sigma^2-(\tr_\Sigma k)^2} .
\end{aligned}
\end{equation}
\end{proof}

\subsection{Parallel spinors on the complete filling}

As in \cite[\S7]{ChowQuasilocal}, we consider on $\mathcal E_g$ the connection
\[
 \nabla^k_Ys=\nabla^g_Ys-\tfrac12\gamma_g(k(Y,\cdot)^\sharp)\Gamma s .
\]
The corresponding Dirac operator is given by $\mathscr D_g+\tfrac12(\tr_g k)\Gamma$. Moreover, its adapted boundary Dirac operator on $\Sigma$ is given by
\[
 \mathscr D^\Sigma_k=\sum_{b=1}^{n-1}\gamma_g(\nu)\gamma_g(e_b)\nabla^k_{e_b},
\]
where $e_1,\ldots,e_{n-1}$ is a local orthonormal frame of $T\Sigma$.

\begin{lemma}\label{lem:complete-estimates}
Suppose that $H_\Sigma+\tr_\Sigma k>0$ on $\Sigma$.
\begin{itemize}
\item[\textup{(i)}] Let $\psi\in\ker\mathscr D^\Sigma_k$ and let $s\in C_c^\infty(M,\mathcal E_g)$ satisfy $(1-\chi)(s-\psi)=0$ on $\Sigma$. Then
\[
\begin{aligned}
 &\int_M|\nabla^k s|^2\,dV_g+\tfrac12\int_\Sigma(H_\Sigma+\tr_\Sigma k)|s-\psi|^2\,dA\\
 &\qquad\leq\int_M\bigl|(\mathscr D_g+\tfrac12(\tr_g k)\Gamma)s\bigr|^2\,dV_g .
\end{aligned}
\]
\item[\textup{(ii)}] Let $D\subseteq M$ be a smooth compact connected domain containing a collar of $\Sigma$. There exists a constant $C_D>0$ such that
\[
 \|s\|_{H^1(D)}\leq C_D\bigl\|(\mathscr D_g+\tfrac12(\tr_g k)\Gamma)s\bigr\|_{L^2(M)}
\]
for every $s\in C_c^\infty(M,\mathcal E_g)$ satisfying $\chi s=s$ on $\Sigma$.
\end{itemize}
\end{lemma}

\begin{proof}
Since $s$ has compact support, we may integrate by parts as in \cite[(7.2)]{ChowQuasilocal}. Assertion \textup{(i)} follows from \cite[Lemmas~4.1, 7.1 and~7.2]{ChowQuasilocal} with $u=1$ and $\mu\geq|J|_g$.

For \textup{(ii)}, by \cite[proof of Lemma~4.2(ii)]{KazarasKhuriLin} and \textup{(i)} with $\psi=0$, we have
\[
\begin{aligned}
 \|s\|_{H^1(D)}
 \leq C_D\bigl(\|\nabla^k s\|_{L^2(D)}+\|s|_\Sigma\|_{L^2(\Sigma)}\bigr)
 \leq C_D'\bigl\|(\mathscr D_g+\tfrac12(\tr_g k)\Gamma)s\bigr\|_{L^2(M)} ,
\end{aligned}
\]
where we have used $\min_\Sigma(H_\Sigma+\tr_\Sigma k)>0$.
\end{proof}

\begin{proposition}\label{prop:complete-extension}
Suppose that $H_\Sigma+\tr_\Sigma k>0$ on $\Sigma$.
\begin{itemize}
\item[\textup{(i)}] The image of $\mathscr D_g+\tfrac12(\tr_g k)\Gamma$ on sections $s\in C_c^\infty(M,\mathcal E_g)$ satisfying $\chi s=s$ on $\Sigma$ is dense in $L^2(M,\mathcal E_g)$.
\item[\textup{(ii)}] The restriction map
\[
 \{s\in C^\infty(M,\mathcal E_g):\nabla^k s=0\}
 \longrightarrow\ker\mathscr D^\Sigma_k,\qquad s\longmapsto s|_\Sigma .
\]
is an isomorphism.
\item[\textup{(iii)}] If $\ker\mathscr D^\Sigma_k\ne0$, the restriction map $H^1(M;\R)\to H^1(\Sigma;\R)$ is injective.
\end{itemize}
\end{proposition}

\begin{proof}
We first prove \textup{(i)}. Note that $\chi$ anticommutes with $\mathscr D^\Sigma$ and with $\gamma_g(\nu)$. Since $M$ is complete, the closure of $\mathscr D_g+\tfrac12(\tr_g k)\Gamma$ on the sections $s\in C_c^\infty(M,\mathcal E_g)$ satisfying $\chi s=s$ on $\Sigma$ is self-adjoint by \cite[Theorem~4.11 and Example~4.20]{BarBallmann}. Let $s\in L^2(M,\mathcal E_g)$ be orthogonal to the image considered in \textup{(i)}. Then $s$ belongs to the kernel of this closure. Hence there exist $s_j\in C_c^\infty(M,\mathcal E_g)$ with $\chi s_j=s_j$ on $\Sigma$ such that
\[
 s_j\longrightarrow s,\qquad \bigl(\mathscr D_g+\tfrac12(\tr_g k)\Gamma\bigr)s_j\longrightarrow0\qquad\text{in }L^2(M).
\]
Let $D\subseteq M$ be a smooth compact connected domain containing a collar of $\Sigma$. By Lemma~\ref{lem:complete-estimates}\textup{(ii)},
\[
 \|s_j\|_{H^1(D)}\leq C_D\bigl\|(\mathscr D_g+\tfrac12(\tr_g k)\Gamma)s_j\bigr\|_{L^2(M)}\longrightarrow0 .
\]
Hence $s|_D=0$ for every such $D$, proving \textup{(i)}.

For \textup{(ii)}, if $\nabla^k s=0$, then $\mathscr D^\Sigma_k(s|_\Sigma)=0$ and $s$ is determined by its value at any point of $\Sigma$. Conversely, let $\psi\in\ker\mathscr D^\Sigma_k$ and extend $\psi$ to $\widetilde\psi\in C_c^\infty(M,\mathcal E_g)$. By \textup{(i)}, there exist $v_j\in C_c^\infty(M,\mathcal E_g)$ with $\chi v_j=v_j$ on $\Sigma$ such that
\[
 \bigl(\mathscr D_g+\tfrac12(\tr_g k)\Gamma\bigr)(\widetilde\psi+v_j)\longrightarrow0\qquad\text{in }L^2(M).
\]
Let $s_j=\widetilde\psi+v_j$. Since $\chi(s_j-s_\ell)=s_j-s_\ell$ on $\Sigma$, Lemma~\ref{lem:complete-estimates}\textup{(ii)} gives
\[
 \|s_j-s_\ell\|_{H^1(D)}
 \leq C_D\bigl\|(\mathscr D_g+\tfrac12(\tr_g k)\Gamma)(s_j-s_\ell)\bigr\|_{L^2(M)}\longrightarrow0 .
\]
Thus $s_j\to s$ in $H^1(D)$ for every such $D$. Since $(1-\chi)(s_j-\psi)=0$ on $\Sigma$, we obtain from Lemma~\ref{lem:complete-estimates}\textup{(i)} that
\[
\begin{aligned}
 \int_D|\nabla^k s|^2\,dV_g+\tfrac12\int_\Sigma(H_\Sigma+\tr_\Sigma k)|s-\psi|^2\,dA
\leq\lim_{j\to\infty}\bigl\|(\mathscr D_g+\tfrac12(\tr_g k)\Gamma)s_j\bigr\|_{L^2(M)}^2=0 .
\end{aligned}
\]
Hence $\nabla^k s=0$ on $M$ and $s|_\Sigma=\psi$. In particular, $\nabla^k s=0$ gives $s\in C^\infty(M,\mathcal E_g)$.

We now prove \textup{(iii)}. Let $\alpha$ be a closed one-form on $M$ with $\alpha|_{T\Sigma}=dh$ for some $h\in C^\infty(\Sigma)$. We extend $h$ smoothly to $M$ and replace $\alpha$ by $\alpha-dh$. Since $\alpha|_{T\Sigma}=0$, the flat unitary connections
\[
 \nabla^W+\mathrm it\alpha\operatorname{Id}_W,\qquad t\in\R,
\]
induce the same operator $\mathscr D^\Sigma_k$ on $\Sigma$. Applying \textup{(ii)} to a fixed nonzero element of $\ker\mathscr D^\Sigma_k$ for each $t$, we obtain $\int_\beta\alpha=0$ for every closed curve $\beta$ in $M$ as in \cite[proof of Proposition~7.3(ii)]{ChowQuasilocal}. Hence $\alpha$ is exact.
\end{proof}

\begin{lemma}\label{lem:timelike-current}
The function $f$ given by Lemma~\ref{lem:equality-collar} extends to a smooth function on $M$ satisfying
\[
 \operatorname{Hess}_g f=\sqrt{1+|df|_g^2}\,k .
\]
Moreover, for the metric $\bar g=g+df\otimes df$, the bundle $\mathcal E_{\bar g}$ admits a nonzero parallel section on $M$.
\end{lemma}

\begin{proof}
We consider $\mathcal T=(\R e_0\oplus TM,-dt^2+g)$ with the connection $\nabla^{\mathcal T}$ and Clifford multiplication $c$ as in \cite[\S8]{ChowQuasilocal}, with $e_0$ future-directed. Define the metric $\bar g=g+df\otimes df$ on $U$. By Lemma~\ref{lem:equality-collar} and \cite[proof of Lemma~6.1]{ChowQuasilocal}, the bundle isometry
\[
 \mathcal L_f:\mathcal T|_U\longrightarrow(\R\partial_t\oplus TU,-dt^2+\bar g)
\]
is parallel. In particular, the future-directed unit timelike vector field
\[
 T=\mathcal L_f^{-1}\partial_t=\sqrt{1+|df|_g^2}\,e_0-\nabla^g f
\]
is parallel on $U$. This induces an isomorphism $\widetilde{\mathcal L}_f:\mathcal E_g|_U\to\mathcal E_{\bar g}$ satisfying
\[
 \nabla^{\bar g}_X(\widetilde{\mathcal L}_f s)=\widetilde{\mathcal L}_f\nabla^k_Xs .
\]

By Lemma~\ref{lem:equality-collar}, there exists a nonzero $\nabla^k$-parallel section of $\mathcal E_g$ on $U$. Since $c(T)^2=\operatorname{Id}$ and $c(T)$ preserves $\nabla^k$-parallel sections by \cite[(8.1)]{ChowQuasilocal}, we can find $0\ne s\in C^\infty(U,\mathcal E_g)$ and $\varepsilon\in\{-1,1\}$ satisfying
\[
 \nabla^k s=0,\qquad c(T)s=\varepsilon s\qquad\text{on }U .
\]
We have $0\ne s|_\Sigma\in\ker\mathscr D^\Sigma_k$. By Proposition~\ref{prop:complete-extension}\textup{(ii)}, $s$ extends to a $\nabla^k$-parallel section on $M$.

Fix a point $p\in\Sigma$. Let $T_1,T_2$ be the parallel transports of $T_p$ along two curves from $p$ to $x\in M$. By \cite[(8.1)]{ChowQuasilocal}, we have $c(T_1)s(x)=\varepsilon s(x)=c(T_2)s(x)$. Consequently,
\[
 0=c(T_1-T_2)^2s(x)=-\langle T_1-T_2,T_1-T_2\rangle s(x) .
\]
Since $s(x)\ne0$ and $T_1-T_2$ is orthogonal to the timelike vector $T_1+T_2$, we have $T_1=T_2$. Thus $T$ extends to a parallel future-directed unit timelike vector field on $M$.

We can write the vector field as $T=Ve_0-\alpha^\sharp$. Then $\alpha|_U=df$, $V=\sqrt{1+|\alpha|_g^2}$ and
\[
 0=\nabla^{\mathcal T}_X T
 =\bigl(X(V)-k(X,\alpha^\sharp)\bigr)e_0+V k(X,\cdot)^\sharp-D_X^g\alpha^\sharp .
\]
Hence $D^g\alpha=Vk$ and $d\alpha=0$. Since $\alpha|_{T\Sigma}=0$, Proposition~\ref{prop:complete-extension}\textup{(iii)} implies that $\alpha$ is exact. Thus we can extend $f$ to $M$ by $f(x)=\int_p^x\alpha$. Then we have
\[
 \operatorname{Hess}_g f=D^g\alpha=Vk=\sqrt{1+|df|_g^2}\,k .
\]
Thus $\mathcal L_f$ is parallel on $M$ by \cite[proof of Lemma~6.1]{ChowQuasilocal}, and $\widetilde{\mathcal L}_f s$ is a nonzero parallel section of $\mathcal E_{\bar g}$.
\end{proof}

\section{Proof of main results}

Throughout this section we take $W=\mathbb C$ with the trivial connection.

\begin{proof}[Proof of Theorem~\ref{thm:boundary-form}]
Let $\ker(\operatorname{Id}\mp\Gamma)$ denote the $\pm1$-eigenbundles of $\Gamma$ on $\mathcal E_g|_\Sigma$. Under the bundle isometry $\mathbb S_g|_\Sigma\longrightarrow\ker(\operatorname{Id}-\Gamma)\subset\mathcal E_g|_\Sigma,\ s\longmapsto\frac1{\sqrt2}(s,is)$, we may identify $\mathbb S_\sigma$ with a subbundle of $\ker(\operatorname{Id}-\Gamma)$ on which $\mathscr D^\Sigma$ agrees with the intrinsic Dirac operator on $\mathbb S_\sigma$ \cite[\S2]{BrendleTsiamisWang}.

Let $\varphi\in C^\infty(\Sigma,\mathbb S_\sigma)$. Since $\chi$ interchanges $\ker(\operatorname{Id}-\Gamma)$ and $\ker(\operatorname{Id}+\Gamma)$ and anticommutes with $\mathscr D^\Sigma$, we have
\[
\begin{aligned}
 |(1-\chi)\varphi|^2&=2|\varphi|^2,\qquad
 |\mathscr D^\Sigma((1-\chi)\varphi)|^2&=|(1+\chi)D^\Sigma\varphi|^2=2|D^\Sigma\varphi|^2.
\end{aligned}
\]
Applying \eqref{eq:shifted} to $(1-\chi)\varphi$ with $w=0$ gives the inequality.

Now suppose equality holds for some $\varphi\ne0$. Then $\psi=(1-\chi)\varphi$ gives equality in \eqref{eq:shifted}. By Lemmas~\ref{lem:equality-collar} and~\ref{lem:timelike-current}, there exists $f\in C^\infty(M)$ such that
\[
 \operatorname{Hess}_g f=\sqrt{1+|df|_g^2}\,k\quad\text{on }M,\qquad f|_\Sigma=0 .
\]
Moreover, there exists a nonzero parallel spinor on $(M,\bar g)$, where $\bar g=g+df\otimes df$. Thus $\operatorname{Ric}_{\bar g}=0$. Since $\bar g\geq g$, $(M,\bar g)$ is complete. By \eqref{eq:base-boundary},
\[
 H_{\bar g}=\sqrt{H_\Sigma^2-(\tr_\Sigma k)^2}>0 .
\]
Hence $M$ is compact by \cite[Theorem~1.1]{LiComparison}. By \cite[(2.3)]{ChowQuasilocal}, the graph of $f$ in $(M\times\R,\bar g-dt^2)$ has induced metric $g$ and second fundamental form $k$ with respect to its future unit normal.

Conversely, suppose $f$ has the stated properties and let $\bar g=g+df\otimes df$. We then choose a unit parallel spinor on $(M,\bar g)$. By the spinorial Gauss formula, its restriction to $\Sigma$ gives a spinor $\varphi$ satisfying
\begin{equation}\label{eq:parallel-boundary-restriction}
 |\varphi|=1,\qquad D^\Sigma\varphi=\pm\tfrac12 H_{\bar g}\varphi .
\end{equation}
Since $f|_\Sigma=0$, \eqref{eq:base-boundary} gives $H_{\bar g}=\sqrt{H_\Sigma^2-(\tr_\Sigma k)^2}$. Thus equality holds.
\end{proof}


\begin{proof}[Proof of Corollary~\ref{thm:spectral-fillin}]
We may assume that $H_\Sigma\geq\sqrt{(\tr_\Sigma k)^2+4\lambda^2}$ on $\Sigma$, since otherwise the inequality is strict.

Suppose $\lambda>0$. We choose a nonzero eigenspinor $\varphi$ with $D^\Sigma\varphi=\pm\lambda\varphi$. Since $H_\Sigma>|\tr_\Sigma k|$, Theorem~\ref{thm:boundary-form} gives
\[
 0\leq\int_\Sigma\frac{H_\Sigma^2-(\tr_\Sigma k)^2-4\lambda^2}{\sqrt{H_\Sigma^2-(\tr_\Sigma k)^2}}\,|\varphi|^2\,dA\leq0 .
\]
Hence $\varphi$ gives equality in Theorem~\ref{thm:boundary-form}. By unique continuation and \eqref{eq:base-boundary},
\[
 H_{g+df\otimes df}=\sqrt{H_\Sigma^2-(\tr_\Sigma k)^2}=2\lambda\qquad\text{on }\Sigma .
\]
Conversely, if $M$ and $f$ satisfy \textup{(i)}, the same identity gives $H_\Sigma=\sqrt{(\tr_\Sigma k)^2+4\lambda^2}$.

Suppose now that $\lambda=0$ and let $0\ne\varphi\in\ker D^\Sigma$. As in the proof of Theorem~\ref{thm:boundary-form}, we apply Corollary~\ref{cor:boundary-estimate}\textup{(ii)} to $(1-\chi)\varphi$ to obtain
\[
 0\leq\int_\Sigma\sqrt{H_\Sigma^2-(\tr_\Sigma k)^2}\,|\varphi|^2\,dA
 \leq 2w\int_\Sigma|\varphi|^2\,dA\qquad(w>0).
\]
Letting $w\downarrow0$ and using unique continuation gives $H_\Sigma=|\tr_\Sigma k|$ on $\Sigma$.

It remains to verify the assumption of Appendix~\ref{app:null-dust}. Suppose in contrary that there exists a smooth initial data set $(M,\widetilde g,\widetilde k)$ agreeing with $(M,g,k)$ outside a compact subset of $M$ such that $\widetilde\mu\geq|\widetilde J|_{\widetilde g}$ on $M$ and
\[
 (\widetilde g,\widetilde k)=(e^{2v}g,e^vk),\qquad
 e^vH_\Sigma(\widetilde g)>H_\Sigma(g)\quad\text{on }\Sigma
\]
for some $v\in C^\infty(\Sigma)$. Let $\widetilde\sigma=\widetilde g|_\Sigma=e^{2v}\sigma$, we have
\[
 H_\Sigma(\widetilde g)>e^{-v}H_\Sigma(g)
 =e^{-v}|\tr_\Sigma k|=|\tr_{\widetilde\sigma}\widetilde k|.
\]
Since $(M,\widetilde g)$ is complete, Theorem~\ref{thm:boundary-form} implies that the Dirac operator $\widetilde D^\Sigma$ of $(\Sigma,\widetilde\sigma)$ has trivial kernel. On the other hand, by \cite[Proposition~2.1]{Ammann},
\[
 \widetilde D^\Sigma\bigl(e^{-\frac{n-2}{2}v}\varphi\bigr)
 =e^{-\frac n2v}D^\Sigma\varphi=0,
\]
a contradiction. The remaining assertions follow from Proposition~\ref{prop:null-dust-embedding}.
\end{proof}


\begin{proof}[Proof of Theorem~\ref{thm:total-curvature}]
Let $\varphi$ be a smooth unit spinor on $\Sigma$. Such a spinor exists since the real rank of $\mathbb S_\sigma$ is $2^{1+\lfloor(n-1)/2\rfloor}>n-1$.

Suppose first that $\sqrt{H_\Sigma^2-(\tr_\Sigma k)^2}$ is nonconstant. Choose $w>0$ so that
\[
 4w=\frac{1}{|\Sigma|_\sigma}\int_\Sigma\sqrt{H_\Sigma^2-(\tr_\Sigma k)^2}\,dA
 -\min_\Sigma\sqrt{H_\Sigma^2-(\tr_\Sigma k)^2} .
\]
As in the proof of Theorem~\ref{thm:boundary-form}, we obtain from \eqref{eq:shifted} that
\[
\begin{aligned}
 &\frac{1}{4|\Sigma|_\sigma}\left(\int_\Sigma\sqrt{H_\Sigma^2-(\tr_\Sigma k)^2}\,dA
 +|\Sigma|_\sigma\min_\Sigma\sqrt{H_\Sigma^2-(\tr_\Sigma k)^2}\right)^2\\
 &=\left(\min_\Sigma\sqrt{H_\Sigma^2-(\tr_\Sigma k)^2}+2w\right)
 \int_\Sigma\left(\sqrt{H_\Sigma^2-(\tr_\Sigma k)^2}-2w\right)dA\\
 &\leq4\int_\Sigma\frac{\min_\Sigma\sqrt{H_\Sigma^2-(\tr_\Sigma k)^2}+2w}
 {\sqrt{H_\Sigma^2-(\tr_\Sigma k)^2}+2w}|D^\Sigma\varphi|^2\,dA\\
 &\leq4\int_\Sigma|D^\Sigma\varphi|^2\,dA .
\end{aligned}
\]
Taking the infimum over $\varphi$ gives the inequality.

We next show that the inequality is strict whenever $\sqrt{H_\Sigma^2-(\tr_\Sigma k)^2}$ is nonconstant. Choose a nonzero smooth function $\eta\geq0$ on $\Sigma$ such that
\[
 \sqrt{H_\Sigma^2-(\tr_\Sigma k)^2}>
 \max\left\{2w,\min_\Sigma\sqrt{H_\Sigma^2-(\tr_\Sigma k)^2}\right\}
 \qquad\text{on }\operatorname{supp}\eta .
\]
By compactness of $\operatorname{supp}\eta$, there exists $C>0$ independent of $\varphi$ such that for all sufficiently small $t>0$,
\[
 (1+t\eta)^2+C^{-1}\leq
 \frac{\sqrt{H_\Sigma^2-(\tr_\Sigma k)^2}+2w}{\min_\Sigma\sqrt{H_\Sigma^2-(\tr_\Sigma k)^2}+2w}
 \qquad\text{on }\operatorname{supp}\eta .
\]
Since $|D^\Sigma((1+t\eta)\varphi)|\leq(1+t\eta)|D^\Sigma\varphi|+t|d\eta|_\sigma$, the Cauchy--Schwarz inequality gives on all of $\Sigma$ that
\[
 \frac{\min_\Sigma\sqrt{H_\Sigma^2-(\tr_\Sigma k)^2}+2w}{\sqrt{H_\Sigma^2-(\tr_\Sigma k)^2}+2w}
 |D^\Sigma((1+t\eta)\varphi)|^2\leq|D^\Sigma\varphi|^2+Ct^2|d\eta|_\sigma^2 .
\]
Applying \eqref{eq:shifted} to $(1-\chi)((1+t\eta)\varphi)$ and taking the infimum over all smooth unit spinors $\varphi$, we obtain
\[
\begin{aligned}
 &\left(\min_\Sigma\sqrt{H_\Sigma^2-(\tr_\Sigma k)^2}+2w\right)
 \int_\Sigma\left(\sqrt{H_\Sigma^2-(\tr_\Sigma k)^2}-2w\right)(1+t\eta)^2\,dA\\
 &\leq4\inf_{|\varphi|\equiv1}\int_\Sigma |D^\Sigma\varphi|^2\,dA
 +4Ct^2\int_\Sigma|d\eta|_\sigma^2\,dA .
\end{aligned}
\]
If equality held in the theorem, we would have equality at $t=0$. Taking the right derivative at $t=0$ would give
\[
 0<\int_\Sigma\left(\sqrt{H_\Sigma^2-(\tr_\Sigma k)^2}-2w\right)\eta\,dA\leq0 .
\]
So $\sqrt{H_\Sigma^2-(\tr_\Sigma k)^2}$ is a constant.

If $\sqrt{H_\Sigma^2-(\tr_\Sigma k)^2}$ is a positive constant, Corollary~\ref{thm:spectral-fillin} and the Rayleigh quotient give
\[
 \sqrt{H_\Sigma^2-(\tr_\Sigma k)^2}\leq2\lambda
 \leq\frac{2}{|\Sigma|_\sigma^{1/2}}\inf_{|\varphi|\equiv1}\|D^\Sigma\varphi\|_{L^2(\Sigma)} .
\]
Equality implies equality in Corollary~\ref{thm:spectral-fillin}\textup{(i)}. Conversely, suppose that \textup{(i)} holds and put $\bar g=g+df\otimes df$. By \eqref{eq:parallel-boundary-restriction} and \eqref{eq:base-boundary}, the restriction of a unit parallel spinor on $(M,\bar g)$ gives a unit spinor $\varphi$ on $\Sigma$ satisfying
\[
 2|D^\Sigma\varphi|=H_{\bar g}=\sqrt{H_\Sigma^2-(\tr_\Sigma k)^2} .
\]
Since $H_{\bar g}$ is constant, equality holds. In particular, the Euclidean ball with $k=0$ attains equality.

Finally, suppose $H_\Sigma=|\tr_\Sigma k|$ on $\Sigma$. If equality holds in Theorem~\ref{thm:total-curvature}, there exists a sequence of smooth unit spinors $\varphi_j$ such that $\|D^\Sigma\varphi_j\|_{L^2(\Sigma)}\to0$. Using elliptic estimate and Rellich's theorem, a subsequence converges weakly in $H^1$ and strongly in $L^2$ to a unit spinor $\varphi$ with $D^\Sigma\varphi=0$. By elliptic regularity, $\varphi$ is smooth. Conversely, a unit harmonic spinor gives equality. The remaining assertions follow from Corollary~\ref{thm:spectral-fillin}\textup{(ii)}.
\end{proof}

\subsection{Proof of Theorem~\ref{thm:riemannian-total-curvature}}

Let $(M^n,g)$, $n\geq3$, be a complete connected Riemannian spin manifold with nonempty compact connected boundary $(\Sigma,\sigma)$. Suppose that $\Scal_g\geq-n(n-1)\kappa^2$ on $M$ for some $\kappa\geq0$.

\begin{lemma}\label{lem:mean-curvature-parameter}
There exists $c>0$ such that for every $p>(n-1)\kappa$ with $\min_\Sigma H_\Sigma+p>0$,
\begin{equation}\label{eq:mean-curvature-parameter}
 \frac{1}{|\Sigma|_\sigma}\int_\Sigma H_\Sigma\,dA+c\,\frac{p^2-(n-1)^2\kappa^2}{1+p^2}
 \leq p+\frac{4}{|\Sigma|_\sigma(\min_\Sigma H_\Sigma+p)}
 \inf_{|\varphi|\equiv1}\int_\Sigma |D^\Sigma\varphi|^2\,dA .
\end{equation}
\end{lemma}

\begin{proof}
Define a smooth symmetric $(0,2)$-tensor $k$ on $M$ by $k=\frac{p}{n-1}g$. Then $J=0$, $\tr_\Sigma k=p$ and
\begin{equation}\label{eq:pure-trace-mu}
 2\mu=\Scal_g+\frac{n}{n-1}p^2\geq\frac{n}{n-1}\bigl(p^2-(n-1)^2\kappa^2\bigr)>0 .
\end{equation}
Let $\varphi$ be a smooth unit spinor on $\Sigma$ and set $\psi=(1-\chi)\varphi/\sqrt2$. As in the proof of Theorem~\ref{thm:boundary-form}, we have $|\psi|=1$ and $|\mathscr D^\Sigma\psi|=|D^\Sigma\varphi|$. We then extend $\psi$ to $\widetilde\psi\in C_c^\infty(M,\mathcal E_g)$. Since $H_\Sigma+\tr_\Sigma k>0$, Proposition~\ref{prop:complete-extension}\textup{(i)} gives, for every $\delta>0$, a section $\xi\in C_c^\infty(M,\mathcal E_g)$ with $\chi\xi=\xi$ on $\Sigma$ such that $s=\widetilde\psi+\xi$ satisfies
\begin{equation}\label{eq:pure-trace-approximation}
 \tfrac12(1-\chi)s|_\Sigma=\psi,\qquad
 \bigl\|(\mathscr D_g+\tfrac12(\tr_g k)\Gamma)s\bigr\|_{L^2(M)}<\delta .
\end{equation}
Since $s=\psi+\xi$ on $\Sigma$ and $\mathscr D^\Sigma_k=\mathscr D^\Sigma-\tfrac12(H_\Sigma+p\chi)$, we obtain from \cite[(7.1), (7.2)]{ChowQuasilocal} that
\begin{equation}\label{eq:pure-trace-green}
\begin{aligned}
 &\int_M\bigl(2|\nabla^k s|^2+\mu|s|^2\bigr)\,dV_g
 +\int_\Sigma(H_\Sigma-p)\,dA-2\bigl\|(\mathscr D_g+\tfrac12(\tr_g k)\Gamma)s\bigr\|_{L^2(M)}^2\\
 &=\int_\Sigma\bigl(4\operatorname{Re}\langle\mathscr D^\Sigma\psi,\xi\rangle-(H_\Sigma+p)|\xi|^2\bigr)\,dA\\
 &=4\int_\Sigma\frac{|D^\Sigma\varphi|^2}{H_\Sigma+p}\,dA
 -\int_\Sigma(H_\Sigma+p)\left|\xi-\frac{2\mathscr D^\Sigma\psi}{H_\Sigma+p}\right|^2\,dA .
\end{aligned}
\end{equation}
On a fixed compact collar $U$ of $\Sigma$, the trace inequality, the inequality $|\nabla^g s|\leq|\nabla^k s|+C_n p|s|$, and the identity $|s|^2=|\psi|^2+|\xi|^2$ on $\Sigma$ give
\[
 |\Sigma|_\sigma=\int_\Sigma |\psi|^2\,dA\leq\int_\Sigma |s|^2\,dA
 \leq C\int_U\bigl(|\nabla^k s|^2+(1+p^2)|s|^2\bigr)\,dV_g .
\]
Multiplying by $(p^2-(n-1)^2\kappa^2)/(1+p^2)$ and using \eqref{eq:pure-trace-mu}, we obtain
\[
\begin{aligned}
 c|\Sigma|_\sigma\frac{p^2-(n-1)^2\kappa^2}{1+p^2}
 &\leq\int_M\bigl(2|\nabla^k s|^2+\mu|s|^2\bigr)\,dV_g\\
 &\leq\int_\Sigma(p-H_\Sigma)\,dA+4\int_\Sigma\frac{|D^\Sigma\varphi|^2}{H_\Sigma+p}\,dA+2\delta^2
\end{aligned}
\]
for some $c>0$ independent of $p$, $\delta$ and $\varphi$. Letting $\delta\downarrow0$, using $H_\Sigma+p\geq\min_\Sigma H_\Sigma+p$ and taking the infimum over $\varphi$ gives \eqref{eq:mean-curvature-parameter}.
\end{proof}

\begin{lemma}\label{lem:harmonic-boundary-filling}
Suppose that $H_\Sigma\equiv(n-1)\kappa$. Let $\varphi$ be a nonzero harmonic spinor on $(\Sigma,\sigma)$.
\begin{itemize}
\item[\textup{(i)}] If $\kappa=0$, then $(M,g)$ carries a nonzero parallel spinor. If $M$ is noncompact, then $\varphi$ is parallel and $(M,g)$ is isometric to $([0,\infty)\times\Sigma,dt^2+\sigma)$.
\item[\textup{(ii)}] If $\kappa>0$, then $\varphi$ is parallel and $(M,g)$ is isometric to $([0,\infty)\times\Sigma,dt^2+e^{-2\kappa t}\sigma)$.
\end{itemize}
\end{lemma}

\begin{proof}
We normalize $\varphi$ so that $\int_\Sigma |\varphi|^2\,dA=|\Sigma|_\sigma$ and set $\psi=(1-\chi)\varphi/\sqrt2$. Then $|\psi|=|\varphi|$, $\chi\psi=-\psi$ and $\mathscr D^\Sigma\psi=0$.

For \textup{(i)}, let $0<\varepsilon<1$ and define a smooth symmetric $(0,2)$-tensor $k$ on $M$ by $k=\frac{\varepsilon}{n-1}g$. As in the proof of Lemma~\ref{lem:mean-curvature-parameter}, we can find $s_\varepsilon\in C_c^\infty(M,\mathcal E_g)$ such that
\[
 \tfrac12(1-\chi)s_\varepsilon|_\Sigma=\psi,\qquad
 \left\|\left(\mathscr D_g+\frac{n\varepsilon}{2(n-1)}\Gamma\right)s_\varepsilon\right\|_{L^2(M)}<\varepsilon .
\]
Since $H_\Sigma=0$, we have
\[
 \int_\Sigma(H_\Sigma-\varepsilon)|\psi|^2\,dA=-\varepsilon\int_\Sigma|\varphi|^2\,dA=-\varepsilon|\Sigma|_\sigma .
\]
Arguing as in \eqref{eq:pure-trace-green} and using $2\mu\geq n\varepsilon^2/(n-1)$, we obtain
\[
\begin{aligned}
 &\int_M\bigl(|\nabla^g s_\varepsilon|^2+\varepsilon^2|s_\varepsilon|^2\bigr)\,dV_g
 +\varepsilon\int_\Sigma |s_\varepsilon|^2\,dA\\
 &\leq C\left(\int_M\bigl(2|\nabla^k s_\varepsilon|^2+\mu|s_\varepsilon|^2\bigr)\,dV_g
 +\varepsilon\int_\Sigma |s_\varepsilon-\psi|^2\,dA+\varepsilon|\Sigma|_\sigma\right)\\
 &\leq C\bigl(2\varepsilon|\Sigma|_\sigma+2\varepsilon^2\bigr)\\
 &\leq C\varepsilon.
\end{aligned}
\]
Together with Lemma~\ref{lem:spinor-poincare}, this implies $\|s_\varepsilon\|_{H^1(D)}\leq C_D$ on every smooth compact connected domain $D\subseteq M$ containing a collar of $\Sigma$. After passing to a subsequence, $s_\varepsilon\rightharpoonup s$ in $H^1(D)$ on each domain of a compact exhaustion, with
\[
 \nabla^g s=0\quad\text{on }M,\qquad \tfrac12(1-\chi)s|_\Sigma=\psi .
\]
We can write $s=(s_1,s_2)$, where $s_1,s_2\in C^\infty(M,\mathbb S_g)$. Then $\nabla^g s_1=\nabla^g s_2=0$. Since $\psi\ne0$, at least one of $s_1,s_2$ is nonzero. In particular, $(M,g)$ is Ricci-flat. If $M$ is noncompact, it follows from \cite[Theorem~C(2)]{Kasue} and $H_\Sigma=0$ that $(M,g)\cong([0,\infty)\times\Sigma,dt^2+\sigma)$. In particular, $\operatorname{Ric}_\sigma=0$. It then follows from the Weitzenb\"ock formula that $\nabla^\sigma\varphi=0$.

We now prove \textup{(ii)}. To that end, we take $k=\kappa g$. Then $J=0$, $2\mu=\Scal_g+n(n-1)\kappa^2\geq0$ and, by \cite[(7.1)]{ChowQuasilocal},
\[
 \mathscr D_k^\Sigma\psi=\mathscr D^\Sigma\psi-\tfrac12(n-1)\kappa(1+\chi)\psi=0 .
\]
Since $H_\Sigma+\tr_\Sigma k=2(n-1)\kappa>0$, Proposition~\ref{prop:complete-extension}\textup{(ii)} gives a $\nabla^k$-parallel spinor $s$ on $M$ with $s|_\Sigma=\psi$. Let $V=|s|^2$. As in \cite[proof of Lemma~8.2]{ChowQuasilocal}, we have
\[
 dV(Y)=\kappa\operatorname{Re}\langle\gamma_g(Y)\Gamma s,s\rangle,\qquad
 \operatorname{Hess}_g V=\kappa^2 Vg .
\]
Hence $|dV|_g\leq\kappa V$ on $M$. On $\Sigma$ we have
\[
 \nu(V)=-\kappa\langle\chi\psi,\psi\rangle=\kappa V,\qquad
 |d_\Sigma V|_\sigma^2=|dV|_g^2-\nu(V)^2\leq0 .
\]
Since $\Sigma$ is connected and $\int_\Sigma V\,dA=|\Sigma|_\sigma$, we obtain $V=1$ and $\nabla^g V=\kappa\nu$ on $\Sigma$. Thus, for $X\in T\Sigma$, we have
\[
 \kappa D_X^g\nu=D_X^g\nabla^g V=\kappa^2 VX=\kappa^2 X .
\]
By the spinorial Gauss formula and $\chi\psi=-\psi$, we obtain
\[
\begin{aligned}
 \nabla^\Sigma_X\psi
 =\nabla^g_Xs+\tfrac{\kappa}{2}\gamma_g(X)\gamma_g(\nu)\psi
 =\tfrac{\kappa}{2}\gamma_g(X)\bigl(\Gamma+\gamma_g(\nu)\bigr)\psi=0.
\end{aligned}
\]
Since $(1+\Gamma)\psi=\sqrt2\,\varphi$, it follows that $\nabla^\sigma\varphi=0$.

It remains to determine the metric $g$. Since
\[
 d\bigl(|dV|_g^2-\kappa^2 V^2\bigr)
 =2\operatorname{Hess}_g V(\nabla^g V,\cdot)-2\kappa^2 V\,dV=0 ,
\]
we have $|dV|_g^2=\kappa^2 V^2$ on $M$. Since $s$ is nowhere zero, we can define $r=-\kappa^{-1}\log V$. Then
\[
\begin{aligned}
 |dr|_g^2&=\frac{|dV|_g^2}{\kappa^2 V^2}=1 ,\\
 \operatorname{Hess}_g r
 &=-\frac{\operatorname{Hess}_g V}{\kappa V}+\frac{dV\otimes dV}{\kappa V^2}
 =\kappa(dr\otimes dr-g) .
\end{aligned}
\]
Moreover, $r=0$ and $\nabla^g r=-\nu$ on $\Sigma$.

Let $\Phi_t$ denote the flow of $\nabla^g r$. For $x\in\Sigma$, we have
\[
 \frac{d}{dt}r(\Phi_t(x))=|\nabla^g r|_g^2=1,\qquad r(\Phi_t(x))=t .
\]
Thus $\Phi_t(x)$ cannot meet with $\Sigma$ for $t>0$. Since $(M,g)$ is complete and $|\nabla^g r|_g=1$, the flow exists for all positive time $t\geq0$. By uniqueness and transversality along $\Sigma$, the map
\[
 \Phi:[0,\infty)\times\Sigma\longrightarrow M,\qquad (t,x)\longmapsto\Phi_t(x)
\]
is an injective local diffeomorphism. Since $r(\Phi_t(x))=t$ and $\Sigma$ is compact, $\Phi$ is proper. Hence $\Phi$ is a diffeomorphism onto $M$. Lastly, we write $\Phi^*g=dt^2+\sigma_t$. We have
\[
 \frac{\partial}{\partial t}\sigma_t=2\Phi_t^*(\operatorname{Hess}_g r)=-2\kappa\sigma_t\qquad
 \sigma_0=\sigma.
\]
This implies that $\Phi^*g=dt^2+e^{-2\kappa t}\sigma$.
\end{proof}

\begin{proof}[Completion of proof of Theorem~\ref{thm:riemannian-total-curvature}]
We may assume that
\[
 \frac12\left(\frac{1}{|\Sigma|_\sigma}\int_\Sigma H_\Sigma\,dA+\min_\Sigma H_\Sigma\right)
 \geq\sqrt{(n-1)^2\kappa^2+\frac{4}{|\Sigma|_\sigma}
 \inf_{|\varphi|\equiv1}\int_\Sigma |D^\Sigma\varphi|^2\,dA} ,
\]
since otherwise the inequality is strict. For $\varepsilon>0$, we define the real number $p$ by
\[
 p=(n-1)\kappa+\frac12\left(\frac{1}{|\Sigma|_\sigma}\int_\Sigma H_\Sigma\,dA-\min_\Sigma H_\Sigma\right)+\varepsilon .
\]
Then $p>(n-1)\kappa$ and $\min_\Sigma H_\Sigma+p\geq 2(n-1)\kappa+\varepsilon$. By \eqref{eq:mean-curvature-parameter}, we have
\[
\begin{aligned}
 &\frac{1}{|\Sigma|_\sigma}\int_\Sigma H_\Sigma\,dA+c\,\frac{p^2-(n-1)^2\kappa^2}{1+p^2}\\
 &\leq p+\frac{\tfrac14\left(\frac{1}{|\Sigma|_\sigma}\int_\Sigma H_\Sigma\,dA+\min_\Sigma H_\Sigma\right)^2-(n-1)^2\kappa^2}{\min_\Sigma H_\Sigma+p}\\
 &\leq p+\frac12\left(\frac{1}{|\Sigma|_\sigma}\int_\Sigma H_\Sigma\,dA+\min_\Sigma H_\Sigma\right)-(n-1)\kappa\\
 &=\frac{1}{|\Sigma|_\sigma}\int_\Sigma H_\Sigma\,dA+\varepsilon .
\end{aligned}
\]
Letting $\varepsilon\downarrow0$ in above gives $p\to(n-1)\kappa$. Thus $H_\Sigma$ is constant and $H_\Sigma\geq(n-1)\kappa$. By Theorem~\ref{thm:total-curvature} with $k=\kappa g$ and our assumption, we obtain
\[
 H_\Sigma^2-(n-1)^2\kappa^2\leq\frac{4}{|\Sigma|_\sigma}
 \inf_{|\varphi|\equiv1}\int_\Sigma|D^\Sigma\varphi|^2\,dA
 \leq H_\Sigma^2-(n-1)^2\kappa^2 .
\]
This proves the inequality in Theorem~\ref{thm:riemannian-total-curvature}. Moreover, equality holds in Theorem~\ref{thm:total-curvature} with $k=\kappa g$.

By Theorem~\ref{thm:total-curvature} and Corollary~\ref{thm:spectral-fillin}, we have
\[
 H_\Sigma=\sqrt{(n-1)^2\kappa^2+4\lambda^2} .
\]
In particular, if $\lambda=0$, then $H_\Sigma=(n-1)\kappa$ and Theorem~\ref{thm:total-curvature}\textup{(ii)} gives a unit harmonic spinor on $\Sigma$.

We first consider the case $\kappa=0$. If $\lambda=0$, Lemma~\ref{lem:harmonic-boundary-filling}\textup{(i)} gives a nonzero parallel spinor on $(M,g)$ and the product splitting when $M$ is noncompact. If $\lambda>0$, then by Corollary~\ref{thm:spectral-fillin}\textup{(i)}, $M$ is compact and there is a function $f$ with
\[
 \operatorname{Hess}_g f=0\quad\text{on }M,\qquad f|_\Sigma=0 ,
\]
such that $(M,g+df\otimes df)$ carries a nonzero parallel spinor. Since $f$ is harmonic, $f=0$ and $(M,g)$ carries a nonzero parallel spinor. Conversely, if $H_\Sigma$ is a nonnegative constant and $(M,g)$ carries a nonzero parallel spinor, then \eqref{eq:parallel-boundary-restriction} gives a unit spinor $\varphi$ on $\Sigma$ with $2|D^\Sigma\varphi|=H_\Sigma$. This gives equality and proves \textup{(i)}.

We now assume that $\kappa>0$. If $\lambda=0$, Lemma~\ref{lem:harmonic-boundary-filling}\textup{(ii)} implies that $(\Sigma,\sigma)$ carries a nonzero parallel spinor and $(M,g)$ is isometric to
\[
 ([0,\infty)\times\Sigma,dt^2+e^{-2\kappa t}\sigma) .
\]
Conversely, on this warped product we have $H_\Sigma=(n-1)\kappa$, and a unit parallel spinor on $\Sigma$ giving equality.

Suppose that $\lambda>0$. By Corollary~\ref{thm:spectral-fillin}\textup{(i)}, $M$ is compact and there is a function $f$ with
\[
 f|_\Sigma=0,\qquad \operatorname{Hess}_g f=\kappa\sqrt{1+|df|_g^2}\,g .
\]
It follows that
\[
 d\sqrt{1+|df|_g^2}
 =\frac{\operatorname{Hess}_g f(\nabla^g f,\cdot)}{\sqrt{1+|df|_g^2}}
 =\kappa\,df .
\]
Hence $\sqrt{1+|df|_g^2}=\kappa f+c$ for some constant $c>0$. Since $\Delta_g f>0$ and $f|_\Sigma=0$, we have $f<0$ in $M^\circ$. By letting $u=-f/(n\kappa c)$, we obtain
\[
 \operatorname{Hess}_g u=-\left(\frac1n-\kappa^2 u\right)g,\qquad
 u>0\quad\text{in }M^\circ,\qquad u|_\Sigma=0 .
\]
By \cite[Lemma~2.3]{AccorneroCiraolo}, $(M,g)$ is isometric to a closed geodesic ball of radius $R$ in hyperbolic space of sectional curvature $-\kappa^2$. Hence
\[
 \sigma=\frac{\sinh^2(\kappa R)}{\kappa^2}g_{\mathbb S^{n-1}},\qquad
 H_\Sigma=(n-1)\kappa\coth(\kappa R) .
\]
Consequently,
\[
 4\lambda^2=H_\Sigma^2-(n-1)^2\kappa^2
 =\frac{(n-1)^2\kappa^2}{\sinh^2(\kappa R)} .
\]
Conversely, applying \eqref{eq:parallel-boundary-restriction} to the Euclidean ball of radius $\kappa^{-1}\sinh(\kappa R)$ gives a unit spinor $\varphi$ on $\Sigma$ with
\[
 2|D^\Sigma\varphi|=\frac{(n-1)\kappa}{\sinh(\kappa R)}=\sqrt{H_\Sigma^2-(n-1)^2\kappa^2} .
\]
This gives equality and proves \textup{(ii)}.
\end{proof}

\appendix

\section{Embedding into a null dust spacetime}\label{app:null-dust}

Let $(M^n,g,k)$, $n\geq3$, be a smooth complete connected initial data set with nonempty compact connected boundary $\Sigma$. Suppose that $\mu\geq|J|_g$ on $M$. We assume throughout the appendix that there is no smooth initial data set $(M,\widetilde g,\widetilde k)$ agreeing with $(g,k)$ outside a compact subset of $M$ such that, for some $v\in C^\infty(\Sigma)$,
\[
\begin{aligned}
 \widetilde\mu&\geq|\widetilde J|_{\widetilde g} &&\text{on }M,\\
 (\widetilde g,\widetilde k)&=(e^{2v}g,e^vk),\qquad e^vH_\Sigma(\widetilde g)>H_\Sigma(g) &&\text{on }\Sigma .
\end{aligned}
\]

Let $\pi^{ij}=k^{ij}-(\tr_g k)g^{ij}$, so that $\operatorname{div}_g\pi=J^\sharp$. For a Riemannian metric $\gamma$ and a symmetric $(2,0)$-tensor $\tau$ on $M$, the constraint map and the modified constraint map of Corvino and Huang \cite{CorvinoHuang} are defined by
\[
\begin{aligned}
 \Phi(\gamma,\tau)&=\left(\Scal_\gamma+\frac{(\tr_\gamma\tau)^2}{n-1}-|\tau|_\gamma^2,\,\operatorname{div}_\gamma\tau\right),\\
 \bar\Phi_{(g,\pi)}(\gamma,\tau)&=\Phi(\gamma,\tau)+\left(0,\tfrac12\bigl(\gamma(J^\sharp,\cdot)\bigr)^{\sharp_g}\right).
\end{aligned}
\]
We denote by $D\bar\Phi_{(g,\pi)}^*$ the formal $L^2$ adjoint of the linearization of $\bar\Phi_{(g,\pi)}$ at $(g,\pi)$ \cite[(3.1)--(3.3)]{HuangLee}.

Let $V\subseteq M$ be a smooth compact connected domain with $\Sigma$ as a boundary component. We denote by $\operatorname{im}D\bar\Phi_{(g,\pi)}$ the image of $D\bar\Phi_{(g,\pi)}$ on $C_c^\infty(V^\circ,\operatorname{Sym}^2T^*M\oplus\operatorname{Sym}^2TM)$. In $C^0(V,\R\oplus TM)$, we consider the convex set
\[
 \mathcal A_V=\left\{
 \Phi(g,\pi)+(n-1)\bigl(-2\Delta_g f,k(\nabla^g f,\cdot)^\sharp\bigr)+(a,Y)
 \,\middle|\,
 \begin{array}{@{}l@{}}
 (a,Y)\in\operatorname{im}D\bar\Phi_{(g,\pi)},\\
 f\in C_c^\infty(M),\quad \nu(f)>0\text{ on }\Sigma,\\
 -\Delta_g f\geq(1+|k|_g)|df|_g\text{ on }M\setminus V
 \end{array}\right\} .
\]

\begin{lemma}\label{lem:constraint-cone}
We have
\[
 \mathcal A_V\cap\{(a,Y)\in C^0(V,\R\oplus TM):a>2|Y|_g\text{ on }V\}=\varnothing .
\]
\end{lemma}

\begin{proof}
Assume in contrary that there exists $(a,Y)$ belongs to this intersection. By definition, there exist $f$ as above and a smooth family $(\gamma_\varepsilon,\tau_\varepsilon)$ with $(\gamma_0,\tau_0)=(g,\pi)$, and $(\gamma_\varepsilon,\tau_\varepsilon)=(g,\pi)$ outside a compact subset of $V^\circ$, such that
\[
 (a,Y)=\Phi(g,\pi)+(n-1)\bigl(-2\Delta_g f,k(\nabla^g f,\cdot)^\sharp\bigr)
 +\left.\partial_\varepsilon\bar\Phi_{(g,\pi)}(\gamma_\varepsilon,\tau_\varepsilon)\right|_{\varepsilon=0} .
\]
For $\varepsilon>0$, define $g_\varepsilon=e^{2\varepsilon f}\gamma_\varepsilon$ and $\pi_\varepsilon=e^{-3\varepsilon f}\tau_\varepsilon$, and let $k_\varepsilon$ be determined by $\pi_\varepsilon$ with respect to $g_\varepsilon$. The conformal change formulas give
\[
\begin{aligned}
 2e^{2\varepsilon f}\mu_\varepsilon
 &=\Scal_{\gamma_\varepsilon}+\frac{(\tr_{\gamma_\varepsilon}\tau_\varepsilon)^2}{n-1}-|\tau_\varepsilon|_{\gamma_\varepsilon}^2
 -(n-1)\varepsilon\bigl(2\Delta_{\gamma_\varepsilon}f+(n-2)\varepsilon|df|_{\gamma_\varepsilon}^2\bigr),\\
 e^{3\varepsilon f}\operatorname{div}_{g_\varepsilon}\pi_\varepsilon
 &=\operatorname{div}_{\gamma_\varepsilon}\tau_\varepsilon
 +\varepsilon\bigl((n-1)\tau_\varepsilon(df,\cdot)-(\tr_{\gamma_\varepsilon}\tau_\varepsilon)\nabla^{\gamma_\varepsilon}f\bigr).
\end{aligned}
\]
Since
\[
\begin{aligned}
 (n-1)\pi(df,\cdot)-(\tr_g\pi)\nabla^g f&=(n-1)k(\nabla^g f,\cdot)^\sharp,\\
 e^{-\varepsilon f}(g^{-1}g_\varepsilon)^{1/2}&=\operatorname{Id}+\tfrac12 g^{-1}(\gamma_\varepsilon-g)+O(\varepsilon^2),
\end{aligned}
\]
we obtain uniformly on $V$ that
\[
\begin{aligned}
 &e^{2\varepsilon f}\left(2\mu_\varepsilon,(g^{-1}g_\varepsilon)^{1/2}\operatorname{div}_{g_\varepsilon}\pi_\varepsilon\right)\\
 &=\Phi(\gamma_\varepsilon,\tau_\varepsilon)+\tfrac12\bigl(0,\bigl((\gamma_\varepsilon-g)(J^\sharp,\cdot)\bigr)^{\sharp_g}\bigr)
 +(n-1)\varepsilon\bigl(-2\Delta_g f,k(\nabla^g f,\cdot)^\sharp\bigr)+O(\varepsilon^2)\\
 &=\Phi(g,\pi)+\bar\Phi_{(g,\pi)}(\gamma_\varepsilon,\tau_\varepsilon)-\bar\Phi_{(g,\pi)}(g,\pi)
 +(n-1)\varepsilon\bigl(-2\Delta_g f,k(\nabla^g f,\cdot)^\sharp\bigr)+O(\varepsilon^2)\\
 &=(1-\varepsilon)\Phi(g,\pi)+\varepsilon(a,Y)+O(\varepsilon^2) .
\end{aligned}
\]
As $(g^{-1}g_\varepsilon)^{1/2}$ is a bundle isometry from $(TM,g_\varepsilon)$ to $(TM,g)$, the triangle inequality gives, for all sufficiently small $\varepsilon>0$,
\[
\begin{aligned}
 2e^{2\varepsilon f}(\mu_\varepsilon-|J_\varepsilon|_{g_\varepsilon})
 &\geq 2(1-\varepsilon)(\mu-|J|_g)+\varepsilon(a-2|Y|_g)-C\varepsilon^2\\
 &\geq\varepsilon\min_V(a-2|Y|_g)-C\varepsilon^2\\
 &>0
\end{aligned}
\]
on $V$. On the other hand the conformal change formula gives on $M\setminus V$ that
\[
 e^{2\varepsilon f}(\mu_\varepsilon-|J_\varepsilon|_{g_\varepsilon})
 \geq\mu-|J|_g+(n-1)\varepsilon|df|_g\left(1-\tfrac{n-2}{2}\varepsilon|df|_g\right)\geq0 .
\]
Moreover, on $\Sigma$ we have
\[
 (g_\varepsilon,k_\varepsilon)=(e^{2\varepsilon f}g,e^{\varepsilon f}k),\qquad
 e^{\varepsilon f}H_\Sigma(g_\varepsilon)=H_\Sigma(g)+(n-1)\varepsilon\nu(f)>H_\Sigma(g) .
\]
This contradicts our assumption.
\end{proof}

\begin{lemma}\label{lem:constraint-variation}
There exist a positive smooth function $u>0$ and a smooth vector field $X$ on $M$ satisfying
\begin{equation}\label{eq:constraint-variation}
 D\bar\Phi_{(g,\pi)}^*(u,X)=0,\qquad |X|_g\leq 2u,\qquad 2\mu u+J(X)=0\qquad\text{on }M
\end{equation}
and $2\nu(u)+k(X,\nu)=0$ on $\Sigma$.
\end{lemma}

\begin{proof}
Taking $f$ supported in a collar of $\Sigma$ in $V$ with $\nu(f)=1$ on $\Sigma$ shows that $\mathcal A_V$ is nonempty. By Lemma~\ref{lem:constraint-cone} and the Hahn--Banach separation theorem, there exists a nonzero continuous linear functional $\Lambda$ on $C^0(V,\R\oplus TM)$ such that
\[
\begin{aligned}
 \Lambda(a,Y)&\leq0 &&\text{for }(a,Y)\in\mathcal A_V,\\
 \Lambda(a,Y)&>0 &&\text{if }a>2|Y|_g\text{ on }V .
\end{aligned}
\]
By continuity, $\Lambda(a,Y)\geq0$ if $a\geq2|Y|_g$. Taking $(a,Y)=(0,0)$ and replacing $f$ by $tf$ in the definition of $\mathcal A_V$, we obtain by letting $t\downarrow0$ that
\[
 0\leq\Lambda(2\mu,J^\sharp)=\Lambda(\Phi(g,\pi))\leq0 .
\]
Since $\Lambda$ is bounded above on $\mathcal A_V$ and $\mathcal A_V+\operatorname{im}D\bar\Phi_{(g,\pi)}=\mathcal A_V$, we have
\[
 \Lambda\big|_{\operatorname{im}D\bar\Phi_{(g,\pi)}}=0,\qquad
 \Lambda\bigl(-2\Delta_g f,k(\nabla^g f,\cdot)^\sharp\bigr)\leq0
\]
for every $f$ in the definition of $\mathcal A_V$.

On $V^\circ$, we can write $\Lambda=(u,X)$ in the sense of distributions with respect to $g$ and $dV_g$. Then $D\bar\Phi_{(g,\pi)}^*(u,X)=0$. The identities \cite[(3.8), (3.9)]{HuangLee} hold distributionally. Taking traces and using $\mathcal L_X g=-4uk$ which is an identity implied by \cite[(3.7)]{HuangLee}, we obtain the elliptic system
\[
\begin{aligned}
 2\Delta_g u&=-\operatorname{div}_g\bigl(k(X,\cdot)^\sharp\bigr)-\frac{2}{n-1}\bigl(2\mu u+J(X)\bigr),\\
 \tr_g (D^g)^2 X^\flat&=-\operatorname{Ric}_g(X,\cdot)-4\operatorname{div}_g(uk)+2\,d(u\tr_g k).
\end{aligned}
\]
By elliptic regularity, $u$ and $X$ are smooth on $V^\circ$, and
\[
 \Lambda(a,Y)=\int_V\bigl(au+g(X,Y)\bigr)\,dV_g
 \qquad\text{for }(a,Y)\in C_c^\infty(V^\circ,\R\oplus TM) .
\]
Choosing some $(a,Y)$ with $a\geq2|Y|_g$, the above gives $|X|_g\leq2u$. Moreover, using a cutoff $0\leq\theta\leq1$ in $C_c^\infty(V^\circ)$, we get
\[
 0\leq\int_V\theta\bigl(2\mu u+J(X)\bigr)\,dV_g
 =\Lambda(2\theta\mu,\theta J^\sharp)\leq\Lambda(2\mu,J^\sharp)=0 .
\]
Hence $(u,X)$ satisfies \eqref{eq:constraint-variation} in $V^\circ$.

We next show that $u\not\equiv0$ in $V^\circ$. Let $r$ be the signed distance to $\partial V$, which is taken negative in $V^\circ$. For $\delta>0$ sufficiently small, we choose $f\in C_c^\infty(M)$ with $f=-e^{-1/(\delta-r)}$ for $|r|<\delta$ and $f=0$ for $r\geq\delta$. Then $\nu(f)>0$ on $\Sigma$ and
\[
 \frac{\Delta_g f}{|df|_g}=\Delta_g r+\frac{2}{\delta-r}-\frac{1}{(\delta-r)^2}
 <-1-|k|_g\qquad(0\leq r<\delta).
\]
In particular, $-\Delta_g f>|k(\nabla^g f,\cdot)|_g$ on $\partial V$. Thus we can find $0\leq\theta\in C_c^\infty(V^\circ)$ such that $\theta-2\Delta_g f>2|k(\nabla^g f,\cdot)|_g$ on $V$. This implies
\[
 0<\Lambda\bigl(\theta-2\Delta_g f,k(\nabla^g f,\cdot)^\sharp\bigr)
 \leq\Lambda(\theta,0)=\int_V\theta u\,dV_g.
\]
Hence $u\not\equiv0$ in $V^\circ$.

Moreover, by \cite[Lemma~3.2, (3.8), (3.9)]{HuangLee}, $(u,du,X,D^gX)$ satisfies a homogeneous linear first-order system with smooth coefficients. Integration along the normal geodesics extends $u,X$ smoothly up to $\partial V$.

We next show that $2\nu(u)+k(X,\nu)=0$ on $\Sigma$. Let $h\in C^\infty(\Sigma)$. Choose $f\in C_c^\infty(M)$ supported in a collar of $\Sigma$ in $V$ such that $f(x,r)=h(x)-Cr^2$ near $\Sigma$. For sufficiently large $C$, we have
\[
 f|_\Sigma=h,\qquad \nu(f)=0,\qquad
 -\Delta_g f=2C-\Delta_\sigma h>|k(\nabla^\sigma h,\cdot)|_g\quad\text{on }\Sigma .
\]
Since $\nu(f)=0$ on $\Sigma$, we may add any real multiple of $f$ to a function in the definition of $\mathcal A_V$. Consequently,
\[
 \Lambda\bigl(-2\Delta_g f,k(\nabla^g f,\cdot)^\sharp\bigr)=0 .
\]
Let $0\leq\theta_j\leq1$ be smooth functions compactly supported in $V^\circ$ with $\theta_j=1$ on $\{r\leq-1/j\}$. Since $-\Delta_g f\geq|k(\nabla^g f,\cdot)|_g$ near $\partial V$, we obtain
\[
\begin{aligned}
 0&=\Lambda\bigl(-2\Delta_g f,k(\nabla^g f,\cdot)^\sharp\bigr)\\
 &\geq\lim_{j\to\infty}\Lambda\bigl(-2\theta_j\Delta_g f,\theta_j k(\nabla^g f,\cdot)^\sharp\bigr)\\
 &=\int_V\bigl(-2u\Delta_g f+k(\nabla^g f,X)\bigr)\,dV_g\\
 &=-\int_V f\bigl(2\Delta_g u+\operatorname{div}_g(k(X,\cdot)^\sharp)\bigr)\,dV_g
 +\int_\Sigma\bigl(2\nu(u)+k(X,\nu)\bigr)h\,dA\\
 &=\int_\Sigma\bigl(2\nu(u)+k(X,\nu)\bigr)h\,dA ,
\end{aligned}
\]
where we used $f|_\Sigma=h$ and $\nu(f)=0$. As $h$ is arbitrary, the assertion follows.

We now construct a solution of \eqref{eq:constraint-variation} on $M$. Fix $p\in M^\circ$ and let $V_j$ be smooth compact connected domains exhausting $M$, each containing $p$ in its interior and having $\Sigma$ as a boundary component. For each $j$, we can find a solution $(u_j, X_j)$ of \eqref{eq:constraint-variation} in $V_j^\circ$. By the preceding argument, $u_j\not\equiv0$, and $u_j,X_j$ extend smoothly to $\partial V_j$ with $2\nu(u_j)+k(X_j,\nu)=0$ on $\Sigma$. As in \cite[proof of Theorem~6.11]{HuangLee}, we normalize $(u_j,X_j)$ so that
\[
 u_j^2+|du_j|_g^2+|X_j|_g^2+|D^gX_j|_g^2=1\qquad\text{at }p .
\]
Passing to a subsequence, we may assume that $(u_j,du_j,X_j,D^gX_j)$ converges at $p$. By \cite[(3.8), (3.9)]{HuangLee} and Gronwall's inequality, $(u_j,X_j)$ converges smoothly on compact subsets of $M$. Hence the limit $(u,X)$ satisfies \eqref{eq:constraint-variation} on $M$ and $2\nu(u)+k(X,\nu)=0$ on $\Sigma$.

Finally, we show that $u>0$ on $M$. Suppose $u(x)=0$ at some $x\in M$. Then $X(x)=0$ since $|X|_g\leq2u$. If $x\in M^\circ$, then $du(x)=0$. If $x\in\Sigma$, then $d(u|_\Sigma)(x)=0$ and $2\nu(u)(x)=-k(X,\nu)(x)=0$. Thus $|X|_g\leq2u=O(d_g(x,\cdot)^2)$ near $x$, which gives $D^gX(x)=0$. By \cite[(3.8), (3.9)]{HuangLee} and Gronwall's inequality, $u=0$ and $X=0$ on $M$, contrary to the normalization at $p$.
\end{proof}

Let $u$ and $X$ be given by Lemma~\ref{lem:constraint-variation}. On $\R\times M$ we consider the Lorentzian metric
\[
 \mathbf g=-4u^2\,dt^2+g_{ij}(dx^i+X^i\,dt)(dx^j+X^j\,dt) .
\]
We choose the time orientation for which $\partial_t-X$ is future-directed.

\begin{proposition}\label{prop:null-dust-embedding}
We have $\mu=|J|_g$ on $M$. Moreover, the following statements hold.
\begin{itemize}
\item[\textup{(i)}] The map
\[
 M\longrightarrow\R\times M,\qquad x\longmapsto(0,x)
\]
is a spacelike isometric embedding of $(M,g)$ into $(\R\times M,\mathbf g)$. Its second fundamental form with respect to the future unit normal $\frac{1}{2u}(\partial_t-X)$ is $k$.
\item[\textup{(ii)}] The vector field $K=\partial_t$ is Killing, and
\[
 \operatorname{Ric}_{\mathbf g}=\frac{\mu}{4u^2}K^\flat\otimes K^\flat,\qquad
 \mathbf g(K,K)\leq0,\qquad \mu\,\mathbf g(K,K)=0 .
\]
\end{itemize}
\end{proposition}

\begin{proof}
By \eqref{eq:constraint-variation}, we have
\[
 0=2\mu u+J(X)\geq2\mu u-|J|_g|X|_g\geq2u(\mu-|J|_g)\geq0 .
\]
Since $u>0$ on $M$, we have $\mu=|J|_g$ and
\[
 2uJ^\sharp+|J|_gX=0,\qquad \mu\bigl(|X|_g^2-4u^2\bigr)=0\qquad\text{on }M .
\]
Thus $(u,X)$ satisfies the system $(\star)$ in \cite[Theorem~5]{HuangLee}. By \cite[Definition~6.2 and Proposition~6.3(2)]{HuangLee}, the embedding $x\mapsto(0,x)$ of $M^\circ$ into $\R\times M^\circ$ has induced metric $g$ and second fundamental form $k$, and on $\R\times M^\circ$ we have
\[
 \operatorname{Ric}_{\mathbf g}-\tfrac12\Scal_{\mathbf g}\,\mathbf g
 =\frac{\mu}{4u^2}K^\flat\otimes K^\flat .
\]
Since $\det\mathbf g=-4u^2\det g<0$ on $\R\times M$, these identities hold up to $\R\times\Sigma$ by smoothness. The metric is independent of $t$, so the vector field $K=\partial_t$ is Killing. Since $\mathbf g(K,K)=|X|_g^2-4u^2\leq0$ and $\mu\,\mathbf g(K,K)=0$, taking trace in the above identity gives $\Scal_{\mathbf g}=0$.
\end{proof}

\end{document}